\PassOptionsToPackage{reqno}{amsmath}
\documentclass[hidelinks]{siamart251216}

\newif\ifcenteredpages
\centeredpagestrue
\ifcenteredpages
\fi

\usepackage[T1]{fontenc}
\usepackage[utf8]{inputenc}
\usepackage{microtype}
\usepackage{amssymb,mathtools,bm}
\usepackage{placeins}
\usepackage[numbers,sort&compress]{natbib}
\graphicspath{{figures/}}
\allowdisplaybreaks[1]
\NewDocumentEnvironment{remark}{o}{%
  \par\addvspace{\medskipamount}\noindent\hspace*{\parindent}%
  \textit{Remark\IfValueT{#1}{ (\textnormal{#1})}.}\enspace\ignorespaces
}{\par\addvspace{\medskipamount}}
\newcommand{\norm}[1]{\left\lVert #1\right\rVert}

\newcommand{\dd}{\mathrm{d}}
\newcommand{\dt}{\Delta t}
\newcommand{\Etil}{\widetilde E}
\newcommand{\Ehat}{\widehat E}

\newcommand{\opnorm}[1]{\norm{#1}_{L^2\to L^2}}

\title{Optimal Error Estimates for a BDF2--RAV Finite Element Approximation of the Cahn--Hilliard Equation}
\author{Na Li\thanks{\raggedright School of Data Science and Computing, Shandong Women's University, Jinan, Shandong 250300, China (\email{35036@sdwu.edu.cn}).}
\and Ping Lin\thanks{\raggedright Division of Mathematics, University of Dundee, Dundee DD1 4HN, United Kingdom (\email{p.lin@dundee.ac.uk}).}
\and Zhaoyang Wang\thanks{\raggedright Corresponding author. Department of Mathematics, Beijing Normal University, Zhuhai, Guangdong 519087, China, and Guangdong-Hong Kong-Macao Joint Laboratory for Mathematical Technology Research and Development, Beijing Normal University, Zhuhai 519087, China (\email{zhaoyang584520@163.com}).}
\and Peipei Zhang\thanks{\raggedright School of Data Science and Computing, Shandong Women's University, Jinan, Shandong 250300, China (\email{ppzhang@sdwu.edu.cn}).}}
\headers{A BDF2-RAV method for the Cahn--Hilliard equation}{N. Li, P. Lin, Z. Wang, and P. Zhang}
\hypersetup{pdftitle={Optimal Error Estimates for a BDF2–RAV Finite Element Approximation of the Cahn–Hilliard Equation},
 pdfauthor={Na Li, Ping Lin, Zhaoyang Wang, Peipei Zhang},bookmarksnumbered=true}

\begin{document}
\begingroup
\spaceskip=3pt plus 1pt minus .75pt\relax
\maketitle
\endgroup
\begin{abstract}
In this paper, we establish optimal error estimates for a fully discrete approximation of the Cahn--Hilliard equation using mixed finite elements in space and the second-order backward differentiation formula (BDF2) combined with the regularized auxiliary variable (RAV) method in time. The proposed scheme conserves the mass of the primary phase-field variable and is unconditionally stable with respect to the relaxed energy.
The phase-field approximation is shown to converge in the $H^1$-norm with an error of $O(\Delta t^2+h^k)$,  where $\Delta t$ is the time step, $h$ is the mesh size, and $k$ is the polynomial degree of the finite element space. A key step in the analysis is to establish a uniform $L^\infty$ bound for the discrete phase-field variable using smoothing estimates for the BDF2 solution operators constructed from the discrete resolvent. Numerical experiments are presented to verify the theoretical results, and comparisons with the scalar auxiliary variable (SAV) method illustrate the advantages of the proposed scheme in terms of accuracy and computational efficiency.
\end{abstract}


\section{Introduction}\label{sec:intro}

Let $\Omega\subset\mathbb{R}^d$, $d=2,3$, be a bounded,
connected Lipschitz domain with outward unit normal
$\boldsymbol n$, and let $T>0$. We consider the numerical
approximation of the Cahn--Hilliard equation with unit mobility,
\begin{equation}\label{eq:intro-ch}
\begin{aligned}
    &\partial_t\phi = \Delta\mu
    && \text{in } \Omega\times(0,T],\\
    &\mu = -\varepsilon^2\Delta\phi + F'(\phi)
    && \text{in } \Omega\times(0,T],\\
    &\partial_{\boldsymbol{n}}\phi
    = \partial_{\boldsymbol{n}}\mu = 0
    && \text{on } \partial\Omega\times(0,T],\\
    &\phi(\cdot,0) = \phi_0
    && \text{in } \Omega.
\end{aligned}
\end{equation}
Here $\phi$ denotes the phase-field variable, $\mu$ is the chemical potential, and $\varepsilon>0$ is the interfacial thickness
parameter. The Cahn--Hilliard equation describes spinodal
decomposition in a binary mixture \cite{CH1958,Cahn1961}.
Its free energy is given by
\begin{equation}\label{eq:intro-free-energy}
    E(\phi)
    = \int_\Omega
      \left(\frac{\varepsilon^2}{2}|\nabla\phi|^2
      + F(\phi)\right)\,\mathrm{d}x,
    \qquad
    F(s)=\frac14(s^2-1)^2.
\end{equation}

The double-well potential $F$ favors the bulk phases
$\phi=\pm1$, while the gradient term penalizes spatial
variations in the composition. Under the homogeneous Neumann
boundary conditions in \eqref{eq:intro-ch}, sufficiently
smooth solutions conserve mass and dissipate free energy
according to
\begin{equation}\label{eq:intro-laws}
    \int_\Omega \phi(x,t)\,\mathrm{d}x
    = \int_\Omega \phi_0(x)\,\mathrm{d}x,
    \qquad
    \frac{\mathrm{d}}{\mathrm{d}t}E(\phi(t))
    = -\|\nabla\mu(t)\|_{L^2(\Omega)}^2.
\end{equation}

Introducing the chemical potential as an independent unknown
gives a system of two
second-order equations, so that both $\phi$ and $\mu$ can
be approximated by continuous Lagrange finite elements.
Elliott et al. \cite{EFM1989} used this mixed formulation to establish error estimates
for a semi-discrete finite element method.
Elliott and Larsson \cite{EL1992} analyzed
both semi-discrete and fully discrete approximations for smooth
and nonsmooth initial data, using backward Euler time stepping in the fully discrete case. Feng and Prohl \cite{FP2004}
derived error bounds for a fully discrete mixed finite element method with explicit
dependence on the interfacial thickness parameter
$\varepsilon$.

In the mixed formulation, mass conservation follows directly
by testing the phase equation with the constant function,
whereas establishing a discrete energy law requires a
suitable treatment of the cubic nonlinearity
$F'(\phi)=\phi^3-\phi$. The convex splitting method
\cite{Eyre1998} decomposes the potential into the difference
of two convex functions, with their derivatives treated
implicitly and explicitly, respectively. Based on this approach, Diegel, Wang, and Wise
\cite{DWW2016} constructed a second-order mixed finite
element scheme and proved its unconditional energy
stability and unique solvability. A key ingredient in
their convergence analysis is a uniform $L^\infty$
bound for the discrete phase-field variable. The implicit treatment of
the cubic term, however, requires a nonlinear solve at each
time step. To avoid nonlinear solves, Wang and Yu
\cite{WY2018} developed second-order linear schemes by
extrapolating the nonlinearity and introducing stabilization
terms. Yan et al. \cite{yan2018second} combined the
second-order backward differentiation formula (BDF2)
with mixed finite elements and Douglas--Dupont
regularization, obtaining an $\ell^\infty(L^2)$ error
estimate without a coupling condition between the mesh
size and the time step.

An alternative approach to the linearization of the
nonlinearity is the scalar auxiliary variable (SAV) method
introduced by Shen, Xu, and Yang \cite{SXY2018,SXY2019}.
For the Cahn--Hilliard equation, the method introduces
a scalar auxiliary variable
\[
q(t)=
\left(\int_\Omega F(\phi)\,\dd x+C_0\right)^{1/2},
\]
where $C_0>0$ is a constant. In the time discretization, the nonlinear term is
approximated by
\[
\frac{q_h^{n+1}F'(\phi_h^{*,n+1})}
{\left(\int_\Omega F(\phi_h^{*,n+1})\,\dd x+C_0\right)^{1/2}},
\]
where $\phi_h^{*,n+1}$ is an explicit approximation to the
phase-field variable at $t_{n+1}$. This treatment, together with an appropriate
discretization of the auxiliary variable equation, leads
to linear schemes satisfying a discrete dissipation law
for a modified energy.
Shen and Xu \cite{SX2018} established first-order temporal
error estimates for SAV schemes, while Chen, Mao, and
Shen \cite{CMS2020} obtained optimal error estimates for
first- and second-order SAV mixed finite element schemes.
Huang and Shen \cite{HS2022} further analyzed
implicit--explicit SAV schemes based on backward
differentiation formulas of orders one through five. More recently, Soenjaya, Lin, and Tran \cite{soenjaya2026error} established optimal-order error estimates in space and first-order error estimates in time for a fully discrete SAV finite element scheme for a diffuse-interface model of tumour growth involving a Cahn–Hilliard-type equation.

Despite its computational efficiency and energy stability, the SAV method may suffer from constraint drift, a phenomenon also encountered in the numerical solution of constrained differential equations \cite{lin1997sequential}. In the SAV method, the discretization of the auxiliary variable equation may lead to a discrepancy between the discrete auxiliary variable and its original definition \cite{JZZ2022, zhang2022generalized}, namely,
\[
q_h^n\neq
\left(\int_\Omega F(\phi_h^n)\,\dd x+C_0\right)^{1/2}.
\]
The resulting discrepancy may accumulate over time,
causing the modified energy to deviate from the original
free energy and adversely affecting the accuracy of the
numerical solution.
Several approaches have been developed to address this
issue. Jiang, Zhang, and Zhao \cite{JZZ2022} introduced
the relaxed SAV (RSAV) method to improve the consistency
of the auxiliary variable through a relaxation step. Zhang and Shen \cite{zhang2022generalized} extended the relaxation strategy to the generalized SAV approach. Cheng, Liu, and Shen \cite{CLS2020} developed a Lagrange
multiplier approach that preserves a discrete dissipation
law for the original energy at the expense of an additional
nonlinear scalar solve. Chen, Wang, and Zhao \cite{CWZ2025}
proposed an improved SAV (iSAV) method that retains the
linearity of the schemes while ensuring original energy
stability under appropriate conditions.

A different treatment of the nonlinearity is provided by
the regularized auxiliary variable (RAV) method introduced
by Wang and Lin \cite{WL2026}. The method introduces a scalar auxiliary variable $r$,
whose exact value is zero, through
\[
    r_t=(F'(\phi),\phi_t)
    -\frac{\mathrm{d}}{\mathrm{d}t}
    \int_\Omega F(\phi)\,\mathrm{d}x,
    \qquad r(0)=0,
\]
and defines a corrected phase-field variable
\[
    \bar\phi=
    \left(1+\frac{r}{E(\phi)+C_0}\right)\phi.
\]
 In the fully discrete scheme,
the explicit nonlinear term is evaluated at
$\bar\phi_h^{*,n+1}$, an extrapolation of the previously
computed corrected phase-field variables.
Unlike the SAV method, which updates the auxiliary variable
through a discrete evolution equation, the RAV method
employs a nearly local correction mechanism in time,
based on the discrete energy relation. As will be shown
in this paper, this correction is governed by variations
in the discrete energy and restores the auxiliary variable
to zero whenever the corresponding energy condition is
satisfied, thereby avoiding the direct accumulation of local
errors in the discretization of the auxiliary variable
evolution equation. Moreover, the RAV scheme removes the implicit coupling between the scalar auxiliary variable
and the phase-field equations at the new time level, resulting in essentially the same computational cost as a conventional implicit–explicit (IMEX) scheme. Zhang et al. \cite{zhang2026original} further
investigated the original energy dissipation properties
of a first-order RAV scheme and its applications to
gradient flows and unconstrained optimization problems.

To combine the computational advantages of the RAV method with the flexibility of finite element methods in handling complex geometries, we study a BDF2--RAV mixed finite element approximation of the Cahn--Hilliard equation. Continuous Lagrange finite elements of degree $k$ are employed for both the phase field and the chemical potential. Our primary objective is to establish optimal error estimates in both space and time. Achieving this objective poses two main challenges in the fully discrete error analysis. First, while the modified energy of the standard SAV scheme directly controls the $H^1$-norm of the discrete phase field, the relaxed energy of the RAV scheme provides a uniform $H^1$ bound only for the corrected phase-field variable. Second, the correction mechanism couples the phase-field error with the auxiliary variable error.

In previous error analyses of SAV finite element schemes \cite{CMS2020}, the $L^\infty$ boundedness of the discrete phase field was established by mathematical induction in conjunction with the error estimates. It may not be easy to apply these analytical approaches to some auxiliary variable formulations of phase-field-related models. We thus consider a different way of conducting convergence analysis in the present work, in the hope of expanding the range of analytical methods for phase-field-related models and general gradient flows. Specifically, we exploit resolvent estimates and the smoothing properties of discrete solution operators. In the present work, we establish the required a priori bounds independently of the convergence analysis by exploiting the cubic growth of the nonlinearity associated with the quartic double-well potential. This observation allows
us to take advantage of the smoothing properties inherent in the fourth-order parabolic structure of the Cahn--Hilliard equation. Motivated by the role of resolvent estimates in the analysis of parabolic finite element methods \cite{Thomee2007} and the smoothing properties of multistep time discretizations \cite{Yan2005,Beale2009}, we derive stability and smoothing estimates for the backward Euler and BDF2 solution operators. To this end, we represent these operators in terms of the discrete resolvent and employ spectral decomposition, together with an analysis of the characteristic roots in the BDF2 case. Combining these estimates with a discrete Duhamel formula and a discrete Sobolev inequality, we derive uniform $L^\infty$ bounds for both the primary and corrected phase fields, as well as a uniform $L^2$ bound for the discrete Laplacian of the primary phase field.

Under suitable regularity assumptions, we establish optimal error estimates of order $O(h^{k+1}+\Delta t^2)$ in the $L^2$-norm and $O(h^k+\Delta t^2)$ in the $H^1$-norm for the phase-field approximation, together with an error estimate of order $O(h^{k+1}+\Delta t^2)$ for the auxiliary variable. These estimates hold uniformly over all time levels without any coupling condition between the mesh size $h$ and the time step $\Delta t$. Numerical experiments verify the theoretical convergence rates and compare the accuracy and computational efficiency of the proposed scheme with those of the standard BDF2--SAV scheme.

The remainder of the paper is organized as follows.
Section \ref{Section2} introduces the BDF2--RAV mixed
finite element scheme and the necessary preliminaries.
Section \ref{Section3} presents the error analysis of the
semi-implicit Euler startup step. Section \ref{Section4}
establishes uniform a priori bounds and optimal error
estimates for the fully discrete scheme.
Section \ref{Section5} presents numerical experiments,
and Section \ref{Section6} gives the concluding remarks.

\section{The BDF2--RAV scheme and finite element preliminaries}
\label{Section2}

\subsection{Preliminaries}
\label{sec:space}

Let $(\cdot,\cdot)$ and $\norm{\cdot}$ denote the $L^2(\Omega)$ inner product and norm. With $E$ as in \eqref{eq:intro-free-energy}, set $\Etil(\phi)=E(\phi)+C_0$ for a fixed $C_0>0$. Following \cite{WL2026}, we augment \eqref{eq:intro-ch} with a scalar \(r\), initialized by \(r(0)=0\), and set
\begin{equation}\label{eq:rav}
\begin{aligned}
 r_t=(F'(\phi),\phi_t)
       -\frac{\dd}{\dd t}\int_\Omega F(\phi)\,\dd x.
 \end{aligned}
\end{equation}
We then define the corrected phase-field variable $\bar\phi=\xi\phi,\ \xi=\frac{\Etil(\phi)+r}{\Etil(\phi)}$. The chain rule gives $r_t=0$. Thus $r\equiv0$, $\xi\equiv1$, and $\bar\phi=\phi$. The denominator is positive since $F\ge0$.

We set $V=H^1(\Omega)$. For \(\phi_t(t)\in L^2(\Omega)\), the mixed
weak formulation of \eqref{eq:intro-ch} seeks \(\phi(t),\mu(t)\in V\)
with \(\phi(0)=\phi_0\) such that

\begin{equation}\label{eq:weak}
\begin{cases}
 (\phi_t,v)+(\nabla\mu,\nabla v)=0, & v\in V,\\
 (\mu,w)=\varepsilon^2(\nabla\phi,\nabla w)+(F'(\phi),w), & w\in V.
\end{cases}
\end{equation}
The RAV formulation consists of \eqref{eq:weak} together with \eqref{eq:rav}.

Let \(\{\mathcal T_h\}\) be a shape-regular, quasi-uniform family of conforming simplicial meshes of \(\Omega\), with maximum element diameter \(h\). For a fixed integer \(k\ge1\), set
\[
 V_h=\{v_h\in C^0(\overline\Omega):
              v_h|_K\in\mathbb P_k(K)\ \text{for all }K\in\mathcal T_h\}
       \subset H^1(\Omega),
\]
where $\mathbb P_k(K)$ denotes the space of polynomials of degree at most $k$ on $K$. We use \(V_h\) for both \(\phi\) and \(\mu\).

We assume $H^2$ regularity for the Neumann problem on $\Omega$. Thus for \(f\in L^2(\Omega)\) with \((f,1)=0\), the solution of
\[
 -\Delta u=f,\qquad \partial_{\boldsymbol n}u=0,\qquad (u,1)=0
\]
satisfies \(\norm{u}_{H^2}\le C_\Omega\norm{f}\). 

We write \(C\) for a generic positive constant independent of \(h\), \(\dt\), and the time index. Constants may depend on the domain, the mesh regularity, the fixed polynomial degree, and the model parameters. The constant \(C_T\) may also depend on \(T\) and the regularity norms of the exact solution. Other subscripts indicate the dependence relevant to a particular estimate. 

For the subsequent analysis, we recall two standard finite element projection operators and their properties (see \cite{BS2008}).

Let \(P_h:L^2(\Omega)\to V_h\) be the \(L^2\)-orthogonal projection defined by \[ (P_hv-v,w_h)=0,\qquad w_h\in V_h. \] On quasi-uniform meshes, \(P_h\) satisfies the following stability and approximation estimates (see \cite{BS2008,CT1987}):

\begin{equation}\label{eq:ph}
\begin{aligned}
 \norm{P_hv}&\le\norm{v},
                 &&v\in L^2(\Omega),\\
 \norm{P_hv}_{H^1}&\le C\norm{v}_{H^1},
                 &&v\in H^1(\Omega),\\
 \norm{P_hv-v}+h\norm{P_hv-v}_{H^1}
 &\le Ch^{k+1}\norm{v}_{H^{k+1}},
                 &&v\in H^{k+1}(\Omega).
\end{aligned}
\end{equation}

The mean-preserving Ritz projection \(R_h:H^1(\Omega)\to V_h\) is defined by
\begin{equation}\label{eq:ritz}
 (\nabla R_hv,\nabla w_h)
 =(\nabla v,\nabla w_h)\quad(w_h\in V_h),
 \qquad (R_hv,1)=(v,1).
\end{equation}
The mean-preserving condition ensures the uniqueness of the Ritz projection. The standard stability and approximation estimates for \(R_h\) are given by (see \cite{CMS2020,BS2008})
\[\norm{R_hv}_{H^1}\le C\norm{v}_{H^1},
 \qquad v\in H^1(\Omega),\]
\begin{equation}\label{eq:ritz-approx}
 \norm{R_hv-v}+h\norm{R_hv-v}_{H^1}
 \le Ch^{k+1}\norm{v}_{H^{k+1}},
 \qquad v\in H^{k+1}(\Omega).
\end{equation}

We next recall the standard discrete Neumann Laplacian \(\Delta_h:V_h\to V_h\) (see \cite{CMS2020}), defined by
\begin{equation}\label{eq:dh}
 (\Delta_hv_h,w_h)=-(\nabla v_h,\nabla w_h),
 \qquad v_h,w_h\in V_h.
\end{equation}

The discrete operator $-\Delta_h$ is self-adjoint and positive semidefinite in $L^2(\Omega)$, and its fractional powers are defined through an $L^2$-orthonormal eigenbasis \cite{FKLL2018}. In particular, $(\Delta_h^2v_h,v_h)=\norm{\Delta_hv_h}^2$ and
\begin{equation}\label{eq:half}
 \norm{(-\Delta_h)^{1/2}v_h}^2
 =(-\Delta_hv_h,v_h)
 =\norm{\nabla v_h}^2,
 \qquad v_h\in V_h.
\end{equation}

The discrete Laplacian is related to the projection operators through the following identity \cite{CMS2020}:
\begin{equation}\label{eq:commute-ritz}
 \Delta_hR_hv=P_h\Delta v,
 \qquad
 v\in H^2(\Omega),\quad
 \partial_{\boldsymbol n}v=0.
\end{equation}

For \(A_h:V_h\to V_h\), we use the induced norm
\[
 \opnorm{A_h}
 =\sup_{0\ne v_h\in V_h}
 \frac{\norm{A_hv_h}}{\norm{v_h}}.
\]

Finally, we recall the following discrete Sobolev
inequality \cite{CMS2020,FHL2007}:
\begin{equation}\label{eq:dsob}
\begin{aligned}
 \norm{v_h}_{L^\infty}
 &\le C\norm{v_h}^{1-d/4}
 \bigl(\norm{v_h}^2+\norm{\Delta_hv_h}^2\bigr)^{d/8}\\
 &\le C\norm{v_h}^{1-d/4}
 \bigl(\norm{v_h}+\norm{\Delta_hv_h}\bigr)^{d/4},
 \qquad v_h\in V_h.
\end{aligned}
\end{equation}

\subsection{The BDF2--RAV finite element scheme}
On the uniform grid \(t_n=n\dt\), \(0\le n\le N\), let \(N\ge2\), \(\dt=T/N\), and write
\[
 D_t v^{n+1}=\frac{3v^{n+1}-4v^n+v^{n-1}}{2\dt},
 \qquad 1\le n\le N-1.
\]
For a fixed \(\lambda>0\), split the derivative of the potential as
\begin{equation}\label{eq:split}
 G(s)=F(s)-\tfrac{\lambda}{2}s^2,\qquad
 F'(s)=\lambda s+G'(s),\qquad G'(s)=s^3-(1+\lambda)s.
\end{equation}

The chemical potential equation in \eqref{eq:intro-ch}
can then be rewritten as
\begin{equation}\label{eq:mu-split}
 \mu=-\varepsilon^2\Delta\phi+\lambda\phi+G'(\phi).
\end{equation}
In the time discretization, the linear terms are treated
implicitly, while the nonlinear term $G'$ is evaluated
at an extrapolation of the corrected phase-field variables
at the two preceding time levels.

Given \(\phi_h^{n-1},\phi_h^n,\bar\phi_h^{n-1},\bar\phi_h^n\) and \(r_h^n\), set \(\psi_h^{n+1}=2\bar\phi_h^n-\bar\phi_h^{n-1}\) as an explicit second-order temporal approximation
to \(\phi(t_{n+1})\). For \(1\le n\le N-1\), find \(\phi_h^{n+1},\mu_h^{n+1}\in V_h\) such that, for all \(v_h,w_h\in V_h\),
\begin{subequations}\label{eq:scheme}
\begin{align}
 (D_t\phi_h^{n+1},v_h)+(\nabla\mu_h^{n+1},\nabla v_h)
 &=0,\label{eq:scheme-mass}\\
 (\mu_h^{n+1},w_h)-\varepsilon^2(\nabla\phi_h^{n+1},\nabla w_h)
       -\lambda(\phi_h^{n+1},w_h)
 &=(G'(\psi_h^{n+1}),w_h).\label{eq:scheme-mu}
\end{align}
\end{subequations}
For \(1\le j\le N\), define
\[
 u_h^j=\frac{3\phi_h^j-\phi_h^{j-1}}{2},
 \qquad
 \delta\phi_h^j=\phi_h^j-\phi_h^{j-1},
\]
where \(u_h^j\) is constructed as a second-order
temporal approximation to \(\phi(t_{j+1/2})\). The discrete energy and its shifted form are defined by
\begin{align}
 E_h^j&=\tfrac{\varepsilon^2}{4}
  \left(\norm{\nabla\phi_h^j}^2
       +\norm{\nabla(2\phi_h^j-\phi_h^{j-1})}^2\right)
       +\int_\Omega F(u_h^j)\,\dd x,\label{eq:eh}\\
 \Etil_h^j&=E_h^j+C_0.\label{eq:etil}
\end{align}

Since the contribution of the quadratic term
$\lambda\phi^2/2$ cancels in the continuous
auxiliary variable equation \eqref{eq:rav},
the latter can equivalently be written as
\[
 r_t=(G'(\phi),\phi_t)
 -\frac{\dd}{\dd t}\int_\Omega G(\phi)\,\dd x.
\]
To construct an energy-stable update of the auxiliary
variable, we supplement a discretization of this
equation with additional terms arising from the
BDF2 energy identity and the discrete energy dissipation.
Let \(\delta^2\phi_h^{n+1}
=\delta\phi_h^{n+1}-\delta\phi_h^n\).
After solving \eqref{eq:scheme}, form the scalar
\begin{equation}\label{eq:Q}
\begin{aligned}
 Q_h^{n+1}={}&r_h^n
       +(G'(\psi_h^{n+1}),\dt D_t\phi_h^{n+1})
       -\int_\Omega
       \bigl[G(u_h^{n+1})-G(u_h^n)\bigr]\,\dd x\\
 &+\tfrac{\lambda}{8}
       \left(\norm{\delta\phi_h^{n+1}}^2
       -\norm{\delta\phi_h^n}^2\right)
       +\tfrac{\varepsilon^2}{4}
       \norm{\nabla\delta^2\phi_h^{n+1}}^2\\
 &+\tfrac{\lambda}{4}
       \norm{\delta^2\phi_h^{n+1}}^2
       +\dt\norm{\nabla\mu_h^{n+1}}^2.
\end{aligned}
\end{equation}
The first three terms in \eqref{eq:Q} correspond to
the discretization of the auxiliary variable equation,
while the remaining terms are introduced to ensure
the exact discrete energy balance
\[
 Q_h^{n+1}=r_h^n+E_h^n-E_h^{n+1},
\]
as will be established in Theorem~\ref{thm:energy}.
We then update
\begin{equation}\label{eq:update}
 r_h^{n+1}=\min\{0,Q_h^{n+1}\},\qquad
 \xi_h^{n+1}
 =\frac{\Etil_h^{n+1}+r_h^{n+1}}{\Etil_h^{n+1}},
 \qquad
 \bar\phi_h^{n+1}=\xi_h^{n+1}\phi_h^{n+1}.
\end{equation}
The denominator satisfies \(\Etil_h^{n+1}\ge C_0>0\).

The correction is activated only when $Q_h^{n+1}<0$;
otherwise, $r_h^{n+1}=0$ and
$\bar\phi_h^{n+1}=\phi_h^{n+1}$.
As shown in the subsequent error analysis, this
energy-based correction preserves the second-order
temporal accuracy of the phase-field approximation. The long-time numerical experiments in
Section~\ref{Section5} further illustrate that the
correction remains inactive at most, or even all,
time levels in the reported tests.

For \(1\le n\le N\), the relaxed energy is \(\Ehat_h^n=\Etil_h^n+r_h^n\). To start the scheme, set
\[
 \phi_h^0=R_h\phi_0,\qquad r_h^0=0,\qquad
 \xi_h^0=1,\qquad \bar\phi_h^0=\phi_h^0.
\]
One semi-implicit Euler step determines \(\phi_h^1,\mu_h^1\in V_h\) from
\begin{equation}\label{eq:start}
\begin{cases}
 \left(\dfrac{\phi_h^1-\phi_h^0}{\dt},v_h\right)
       +(\nabla\mu_h^1,\nabla v_h)=0, & v_h\in V_h,\\[0.5ex]
 (\mu_h^1,w_h)=\varepsilon^2(\nabla\phi_h^1,\nabla w_h)
       +\lambda(\phi_h^1,w_h)+(G'(\phi_h^0),w_h), & w_h\in V_h.
\end{cases}
\end{equation}
Evaluate \(E_h^1\) by \eqref{eq:eh} and take
\begin{equation}\label{eq:init-r}
 r_h^1=0,\qquad \xi_h^1=1,\qquad \bar\phi_h^1=\phi_h^1.
\end{equation}
Thus \(\Ehat_h^1=\Etil_h^1\). Lemma~\ref{lem:start} gives the required \(O(\dt^2)\) temporal accuracy for the phase-field variable at \(t_1\).

\subsection{Solvability, mass conservation, and energy stability}

\begin{theorem}[Unique solvability]\label{thm:solvable}
For every \(\dt>0\), the startup problem \eqref{eq:start} and each BDF2 step \eqref{eq:scheme}, \eqref{eq:Q}--\eqref{eq:update} have a unique solution.
\end{theorem}

\begin{proof}
In operator form, \eqref{eq:scheme} reads
\begin{align}
 D_t\phi_h^{n+1}&=\Delta_h\mu_h^{n+1},\label{eq:disc12}\\
 \mu_h^{n+1}&=-\varepsilon^2\Delta_h\phi_h^{n+1}
        +\lambda\phi_h^{n+1}+P_hG'(\psi_h^{n+1}).\label{eq:disc13}
\end{align}
Eliminating the chemical potential variable gives
\begin{equation}\label{eq:invert}
 \left(\tfrac32 I-\lambda\dt\Delta_h+\varepsilon^2\dt\Delta_h^2\right)
     \phi_h^{n+1}
 =2\phi_h^n-\tfrac12\phi_h^{n-1}+\dt\Delta_hP_hG'(\psi_h^{n+1}).
\end{equation}
The startup problem has the same reduced operator with \(I\) in place of \(\tfrac32 I\) and right-hand side \(\phi_h^0+\dt\Delta_hP_hG'(\phi_h^0)\). For either coefficient \(a=1,\tfrac32\), the operator
\(A_a=aI-\lambda\dt\Delta_h+\varepsilon^2\dt\Delta_h^2\) satisfies
\[
 (A_av_h,v_h)=a\norm{v_h}^2+\lambda\dt\norm{\nabla v_h}^2
              +\varepsilon^2\dt\norm{\Delta_hv_h}^2
              \ge a\norm{v_h}^2.
\]
Hence both operators are invertible on \(V_h\). Once the phase-field variable is known, the chemical-potential equation fixes \(\mu_h\) at that level. The explicit scalar updates are unique since \(\Etil_h^j\ge C_0\).
\end{proof}

\begin{theorem}[Mass conservation]\label{thm:mass}
The phase-field variable satisfies
\[
 \int_\Omega\phi_h^n\,\dd x=\int_\Omega\phi_0\,\dd x,
 \qquad 0\le n\le N.
\]
\end{theorem}

\begin{proof}
Set \(m^n=(\phi_h^n,1)\). The Ritz condition gives \(m^0=(\phi_0,1)\).
Testing \eqref{eq:start} and \eqref{eq:scheme-mass} with \(1\) gives
\(m^1=m^0\) and \(3(m^{n+1}-m^n)=m^n-m^{n-1}\), respectively. All
mass increments therefore vanish.
\end{proof}

\begin{theorem}[Discrete dissipation law for the relaxed energy]\label{thm:energy}
For \(1\le n\le N-1\),
\begin{equation}\label{eq:e-fanwei}
 0<C_0\le\Ehat_h^{n+1}\le\Ehat_h^n\le\Ehat_h^1=\Etil_h^1.
\end{equation}
On each BDF2 step, \(E_h^{n+1}\le E_h^n\) if and only if \(Q_h^{n+1}\ge r_h^n\). For \(1\le n\le N\), the relaxed energy is
\[
 \Ehat_h^n=\min_{1\le j\le n}\Etil_h^j
          =C_0+\min_{1\le j\le n}E_h^j,
\]
and the correction satisfies
\begin{equation}\label{eq:r-min}
 r_h^n=\min_{1\le j\le n}E_h^j-E_h^n\le0,
 \qquad 0<\xi_h^n\le1.
\end{equation}
\end{theorem}
\begin{proof}
Choose \(v_h=\dt\mu_h^{n+1}\) and
\(w_h=\dt D_t\phi_h^{n+1}\) in \eqref{eq:scheme}.
Subtracting the second tested equation from the
first gives
\[
\begin{aligned}
 0={}&\varepsilon^2
 (\nabla\phi_h^{n+1},\dt D_t\nabla\phi_h^{n+1})
 +\lambda(\phi_h^{n+1},\dt D_t\phi_h^{n+1})\\
 &+(G'(\psi_h^{n+1}),\dt D_t\phi_h^{n+1})
 +\dt\norm{\nabla\mu_h^{n+1}}^2.
\end{aligned}
\]
For \(a,b,c\) in a real inner product space, we have
\begin{equation}\label{eq:bdf-identity}
 2(3a-4b+c,a)
 =\norm{a}^2+\norm{2a-b}^2
 -\norm{b}^2-\norm{2b-c}^2
 +\norm{a-2b+c}^2.
\end{equation}

Applying \eqref{eq:bdf-identity} to the first two
terms with
\[
 (a,b,c)=(\nabla\phi_h^{n+1},
          \nabla\phi_h^n,\nabla\phi_h^{n-1})
 \quad\text{and}\quad
 (a,b,c)=(\phi_h^{n+1},\phi_h^n,\phi_h^{n-1}),
\]
respectively, and noting that, by the parallelogram
identity, \eqref{eq:split}, and \eqref{eq:eh},
\[
\begin{aligned}
 &\frac{\varepsilon^2}{4}
 \left(\norm{\nabla\phi_h^j}^2
 +\norm{\nabla(2\phi_h^j-\phi_h^{j-1})}^2\right)+\frac{\lambda}{4}
 \left(\norm{\phi_h^j}^2
 +\norm{2\phi_h^j-\phi_h^{j-1}}^2\right)\\
 &=E_h^j-\int_\Omega G(u_h^j)\,\dd x
 +\frac{\lambda}{8}\norm{\delta\phi_h^j}^2,
 \qquad j=n,n+1,
\end{aligned}
\]
we obtain
\[
\begin{aligned}
 0={}&E_h^{n+1}-E_h^n
 +(G'(\psi_h^{n+1}),\dt D_t\phi_h^{n+1})-\int_\Omega
 \bigl[G(u_h^{n+1})-G(u_h^n)\bigr]\,\dd x\\
 &+\frac{\lambda}{8}
 \left(\norm{\delta\phi_h^{n+1}}^2
 -\norm{\delta\phi_h^n}^2\right)
 +\frac{\varepsilon^2}{4}
 \norm{\nabla\delta^2\phi_h^{n+1}}^2+\frac{\lambda}{4}
 \norm{\delta^2\phi_h^{n+1}}^2
 +\dt\norm{\nabla\mu_h^{n+1}}^2.
\end{aligned}
\]
Recalling the definition of $Q_h^{n+1}$ in
\eqref{eq:Q}, we arrive at the discrete energy balance
\begin{equation}\label{eq:e-balance}
 E_h^{n+1}-E_h^n+Q_h^{n+1}-r_h^n=0.
\end{equation}

It follows immediately that $E_h^{n+1}\le E_h^n$
if and only if $Q_h^{n+1}\ge r_h^n$.
More importantly, \eqref{eq:e-balance} reveals that
$Q_h^{n+1}$ is determined by the discrete energies:
\[
 Q_h^{n+1}=\Ehat_h^n-\Etil_h^{n+1}.
\]
Thus, the auxiliary variable update \eqref{eq:update}
leads to
\[
\begin{aligned}
 \Ehat_h^{n+1}
 =\Etil_h^{n+1}
 +\min\{0,\Ehat_h^n-\Etil_h^{n+1}\}=\min\{\Etil_h^{n+1},\Ehat_h^n\}.
\end{aligned}
\]
Iterating this relation from $\Ehat_h^1=\Etil_h^1$
yields
\[
 \Ehat_h^n=\min_{1\le j\le n}\Etil_h^j
 =C_0+\min_{1\le j\le n}E_h^j.
\]
Since $E_h^j\ge0$, the relaxed energy is nonincreasing
and bounded below by $C_0$, which proves
\eqref{eq:e-fanwei}. Moreover,
\[
 r_h^n=\Ehat_h^n-\Etil_h^n
 =\min_{1\le j\le n}E_h^j-E_h^n\le0.
\]
Finally, $C_0\le\Ehat_h^n\le\Etil_h^n$ implies
\[
 0<\xi_h^n=\frac{\Ehat_h^n}{\Etil_h^n}\le1.
\]
\end{proof}

\begin{remark}[Relaxed energy dissipation
and the correction mechanism]
The energy dissipation law \eqref{eq:e-fanwei}
concerns the relaxed energy rather than the original
energy $E(\phi_h^n)$ and holds from the first time
level onward. By \eqref{eq:e-balance} and \eqref{eq:r-min},
we have
\[
 Q_h^{n+1}=\min_{1\le j\le n}E_h^j-E_h^{n+1}.
\]
Hence, the correction is activated if and only if
$E_h^{n+1}>\min_{1\le j\le n}E_h^j$.
Moreover, by \eqref{eq:update} and \eqref{eq:e-balance},
\[
 \Ehat_h^{n+1}-\Ehat_h^n
 =-\max\{0,Q_h^{n+1}\}.
\]
In particular, whenever the correction is activated, the relaxed energy remains unchanged, even if $\norm{\nabla\mu_h^{n+1}}>0$. Actually, the corresponding energy dissipation term is small, as the error estimates established below imply that $\dt\norm{\nabla\mu_h^{n+1}}^2=O(h^{k+1}+\dt^2)$.
\end{remark}

\subsection{Regularity assumptions and error notation}

The energy comparison in Section~\ref{sec:energy-comparison} uses the exact solution at \(t_n+\dt/2\), including the last time level \(t_N=T\). We therefore assume that the solution satisfies the Cahn--Hilliard system, the homogeneous Neumann conditions, and the energy law \eqref{eq:intro-laws} on a fixed interval \([0,T_*]\), with
$T_*\geq T+\dt/2$. We assume
\(\partial_{\boldsymbol n}\phi_0=0\) and
\begin{equation}\label{eq:reg}
\begin{aligned}
\phi &\in L^\infty(0,T_*;H^{k+1}(\Omega))
       \cap L^\infty(0,T_*;W^{1,\infty}(\Omega)),\\
\mu,\ \phi_t &\in L^\infty(0,T_*;H^{k+1}(\Omega)),\\
\phi_{tt},\ \phi_{ttt} &\in L^\infty(0,T_*;H^1(\Omega)),\\
\partial_t[G'(\phi)]
  &\in L^\infty(0,T_*;H^{\max\{3,k+1\}}(\Omega)).
\end{aligned}
\end{equation}

These assumptions give \(\phi\in C([0,T_*];H^{k+1}(\Omega))\) and \(\phi_t\in C([0,T_*];H^1(\Omega))\). The uniform \(W^{1,\infty}\) bound for \(\phi\) extends to every time by weak-* compactness and the continuity of \(\phi\) in \(H^{k+1}\). The identity \(\mu=-\varepsilon^2\Delta\phi+F'(\phi)\) gives continuity of \(\mu\) in \(L^2\). Weak lower semi-continuity extends its uniform \(H^{k+1}\) bound to all times, and interpolation then gives continuity in \(H^1\). Thus we may evaluate \eqref{eq:weak} at the time nodes.

We decompose each error into its Ritz projection error and its discrete component,
\[
\begin{aligned}
\rho_\phi^n&=R_h\phi(t_n)-\phi(t_n),&
\theta_\phi^n&=\phi_h^n-R_h\phi(t_n),& 0&\le n\le N,\\
\rho_\mu^n&=R_h\mu(t_n)-\mu(t_n),&
\theta_\mu^n&=\mu_h^n-R_h\mu(t_n),& 1&\le n\le N.
\end{aligned}
\]
The projection estimate \eqref{eq:ritz-approx} gives
\begin{align}
\norm{\rho_\phi^n}+h\norm{\rho_\phi^n}_{H^1}
&\le C_T h^{k+1}, &&0\le n\le N,\label{eq:rho}\\
\norm{\rho_\mu^n}+h\norm{\rho_\mu^n}_{H^1}
&\le C_T h^{k+1}, &&1\le n\le N.\label{eq:rho-mu}
\end{align}
Since \(\phi_h^0=R_h\phi_0\), the initial discrete error vanishes. Mass conservation for the exact and discrete solutions and the mean-preserving property of \(R_h\) imply
\begin{equation}\label{eq:zero-mean}
\theta_\phi^0=0,\qquad
(\theta_\phi^n,1)=0\quad(0\le n\le N).
\end{equation}

For a spatial normed space $X$, we define the discrete
time norms by
\[
 \norm{v}_{L^\infty(X)}
 =\max_{0\le n\le N}\norm{v^n}_X,\qquad
 \norm{w}_{L^2(X)}
 =\left(\dt\sum_{n=2}^N\norm{w^n}_X^2\right)^{1/2}.
\]
The former is used for the phase-field error over
all time levels, while the latter is used for the
chemical potential error over the BDF2 time levels.

\section{Error estimates for the startup step}
\label{Section3}

We estimate the error after the single semi-implicit Euler step \eqref{eq:start}. Its phase-field error supplies the starting value for the BDF2 estimate, while the chemical potential variable at \(t_1\) requires a separate bound.

\subsection{Startup error equations and solution operator}

Subtracting \eqref{eq:weak} at \(t_1\) from \eqref{eq:start} and
using the splitting \eqref{eq:split} and Ritz orthogonality, we obtain,
for all \(v_h,w_h\in V_h\),
\begin{subequations}\label{eq:start-weak-err}
\begin{align}
\left(\frac{\theta_\phi^1-\theta_\phi^0}{\dt},v_h\right)
+(\nabla\theta_\mu^1,\nabla v_h)
&=(R_1,v_h),\\
(\theta_\mu^1,w_h)-\varepsilon^2(\nabla\theta_\phi^1,\nabla w_h)
  -\lambda(\theta_\phi^1,w_h)
&=(Z_1,w_h),
\end{align}
\end{subequations}
where
\[
\begin{aligned}
R_1&=\phi_t(t_1)-\frac{R_h\phi(t_1)-R_h\phi(t_0)}{\dt},\\
Z_1&=G'(\phi_h^0)-G'(\phi(t_1))+\lambda\rho_\phi^1-\rho_\mu^1.
\end{aligned}
\]
Let \(L_h=\varepsilon^2\Delta_h^2-\lambda\Delta_h\). Since \(L_h\) is self-adjoint and positive semidefinite, the resolvent of \(-L_h\) is well defined for every real \(\zeta>0\):
\[
 \mathcal R_h(\zeta)=(\zeta I+L_h)^{-1}.
\]
The backward Euler solution operator is the scaled resolvent
\[
 S_{1,h}=(I+\dt L_h)^{-1}=\dt^{-1}\mathcal R_h(\dt^{-1}).
\]
The second equation gives
\(\theta_\mu^1=(\lambda I-\varepsilon^2\Delta_h)\theta_\phi^1+P_hZ_1\).
Substituting this identity and \(\theta_\phi^0=0\) into the first
equation yields
\begin{equation}\label{eq:start-err}
\theta_\phi^1=\dt S_{1,h}(P_hR_1+\Delta_hP_hZ_1).
\end{equation}

\begin{lemma}[Stability and smoothing estimates
for the backward Euler solution operator]
\label{lem:start-spectral}
For every \(v_h\in V_h\),
\begin{equation}\label{eq:start-spectral}
\norm{(-\Delta_h)^\beta S_{1,h}v_h}
\le \varepsilon^{-\beta}\dt^{-\beta/2}\norm{v_h},
\qquad 0<\beta\le2,
\end{equation}
and
\begin{equation}\label{eq:start-spe}
\norm{S_{1,h}v_h}\le\norm{v_h}.
\end{equation}
\end{lemma}

\begin{proof}
On an eigenfunction of \(-\Delta_h\) with eigenvalue
\(\kappa\ge0\), \(S_{1,h}\) acts by multiplication by
\([1+\dt(\varepsilon^2\kappa^2+\lambda\kappa)]^{-1}\).
This multiplier lies in \((0,1]\).
Moreover, since $\lambda>0$, we have
\[
\frac{\kappa^\beta}
 {1+\dt(\varepsilon^2\kappa^2+\lambda\kappa)}
\le \frac{\kappa^\beta}{1+\dt\varepsilon^2\kappa^2}
\le \varepsilon^{-\beta}\dt^{-\beta/2},
\qquad 0<\beta\le2.
\]
The second inequality follows from
$x^{\beta/2}\le1+x$ with $x=\dt\varepsilon^2\kappa^2$.
Both estimates now follow by expanding \(v_h\)
in an \(L^2\)-orthonormal eigenbasis of \(-\Delta_h\).
\end{proof}

Since \(S_{1,h}\) commutes with every power of
\(-\Delta_h\), the estimates for \(S_{1,h}\)
also hold in \(H^1\) by \eqref{eq:half}.
In particular, for \(\ell=0,1\) with \(H^0=L^2\),
\[
\norm{S_{1,h}v_h}_{H^\ell}\le\norm{v_h}_{H^\ell},
\qquad
\dt\norm{\Delta_h S_{1,h}v_h}_{H^\ell}
\le\varepsilon^{-1}\dt^{1/2}\norm{v_h}_{H^\ell}.
\]

\subsection{Phase-field and chemical-potential estimates at the first time level}

\begin{lemma}[Startup phase-field error and discrete Laplacian bounds]
\label{lem:start}
Under \eqref{eq:reg} and the spatial assumptions of Section \ref{sec:space},
\begin{equation}\label{eq:start-order}
\norm{\theta_\phi^1}\le C_T(h^{k+1}+\dt^2),\qquad
\norm{\theta_\phi^1}_{H^1}\le C_T(h^k+\dt^2).
\end{equation}
The initial and startup phase-field variables satisfy
\begin{equation}\label{eq:start-bounds}
\norm{\phi_h^0}+\norm{\phi_h^1}
+\norm{\Delta_h\phi_h^0}+\norm{\Delta_h\phi_h^1}\le C_T.
\end{equation}
\end{lemma}

\begin{proof}
Integration by parts in time gives
\[
R_1=\frac{1}{\dt}\int_0^{t_1}\tau\phi_{tt}(\tau)\,\dd\tau
    -\frac{1}{\dt}(R_h-I)\int_0^{t_1}\phi_t(\tau)\,\dd\tau .
\]
The first term is \(O(\dt)\) in \(H^1\).
For the second term we use \eqref{eq:ritz-approx}
and the \(H^{k+1}\) bound on \(\phi_t\) to obtain
\begin{equation}\label{eq:R1}
\norm{R_1}_{H^\ell}\le C_T(\dt+h^{k+1-\ell}),
\qquad \ell=0,1.
\end{equation}

Write \(Z_1=Z_{1,s}+Z_{1,t}\), where
\[
\begin{aligned}
Z_{1,s}&=G'(R_h\phi_0)-G'(\phi_0)
+\lambda\rho_\phi^1-\rho_\mu^1,\\
Z_{1,t}&=G'(\phi_0)-G'(\phi(t_1)).
\end{aligned}
\]
Ritz stability, \(\Delta_hR_h\phi_0=P_h\Delta\phi_0\),
and \eqref{eq:dsob} imply
\(\norm{R_h\phi_0}_{L^\infty}\le C_T\).
Thus \(G'\) and \(G''\) are Lipschitz on a fixed
interval containing the ranges of \(R_h\phi_0\)
and \(\phi_0\).
For the gradient, we have
\[
\begin{aligned}
\nabla[G'(R_h\phi_0)-G'(\phi_0)]
={}&G''(R_h\phi_0)\nabla(R_h\phi_0-\phi_0)\\
&+[G''(R_h\phi_0)-G''(\phi_0)]\nabla\phi_0 .
\end{aligned}
\]
Using the Lipschitz continuity of $G'$ and $G''$
on this interval, the bound
$\nabla\phi_0\in L^\infty$, and
\eqref{eq:rho}--\eqref{eq:rho-mu}, we obtain
\begin{equation}\label{eq:Z1s}
\norm{Z_{1,s}}+h\norm{Z_{1,s}}_{H^1}
\le C_T h^{k+1}.
\end{equation}

For the temporal remainder, integrate
\(\partial_t[G'(\phi)]\) from \(0\) to \(t_1\).
The last assumption in \eqref{eq:reg} yields
\begin{equation}\label{eq:Z1t}
\norm{Z_{1,t}}_{H^{\max\{3,k+1\}}}\le C_T\dt.
\end{equation}
By the chain rule,
\(\partial_{\boldsymbol n}G'(\phi)
=G''(\phi)\partial_{\boldsymbol n}\phi\).
The Neumann condition at \(0\) and \(t_1\) thus gives
\(\partial_{\boldsymbol n}Z_{1,t}=0\).
We may therefore apply \eqref{eq:commute-ritz}
to the Ritz component of
\(P_hZ_{1,t}=R_hZ_{1,t}+(P_h-R_h)Z_{1,t}\).
For \(\ell=0,1\), the \(H^3\) bound in
\eqref{eq:Z1t} gives
\[
\norm{\Delta_hR_hZ_{1,t}}_{H^\ell}
=\norm{P_h\Delta Z_{1,t}}_{H^\ell}
\le C_T\dt,
\]
while its \(H^{k+1}\) bound and \eqref{eq:ph} and \eqref{eq:ritz-approx} give
\[
\norm{(P_h-R_h)Z_{1,t}}_{H^\ell}
\le C_T\dt h^{k+1-\ell}.
\]

Substituting the decompositions of $Z_1$ and
$P_hZ_{1,t}$ into \eqref{eq:start-err}, we obtain
\[
\begin{aligned}
\theta_\phi^1
={}\dt S_{1,h}P_hR_1
+\dt S_{1,h}\Delta_hP_hZ_{1,s}+\dt S_{1,h}\Delta_hR_hZ_{1,t}+\dt S_{1,h}\Delta_h(P_h-R_h)Z_{1,t}.
\end{aligned}
\]
Applying the stability estimates for $S_{1,h}$
to the first and third terms, the smoothing estimates
to the second and fourth terms, and using the
$H^\ell$ stability of $P_h$, we obtain
\[
\begin{aligned}
\norm{\theta_\phi^1}_{H^\ell}
\le{}& C\dt\norm{R_1}_{H^\ell}+C_\varepsilon\dt^{1/2}
   \bigl(\norm{Z_{1,s}}_{H^\ell}
        +\norm{(P_h-R_h)Z_{1,t}}_{H^\ell}\bigr)\\
&\quad{}+\dt\norm{\Delta_hR_hZ_{1,t}}_{H^\ell}\\
\le{}& C_T(h^{k+1-\ell}+\dt^2),
\end{aligned}
\]
by \eqref{eq:R1}, \eqref{eq:Z1s},
\eqref{eq:Z1t}, the two preceding projection estimates,
and \(\dt\le T\).
This proves \eqref{eq:start-order}.

For \eqref{eq:start-bounds}, Ritz stability and
\(\Delta_h\phi_h^0=P_h\Delta\phi_0\) give
\(\norm{\phi_h^0}_{H^1}
+\norm{\Delta_h\phi_h^0}\le C_T\).
Since \(G'\) is cubic and
\(H^1(\Omega)\hookrightarrow L^6(\Omega)\),
\(\norm{G'(\phi_h^0)}\le C_T\).
Eliminating \(\mu_h^1\) in \eqref{eq:start} yields
\[
\phi_h^1=S_{1,h}\phi_h^0
+\dt\Delta_h S_{1,h}P_hG'(\phi_h^0).
\]
Using \eqref{eq:start-spe} for the
initial phase-field variable,
the commutativity of \(S_{1,h}\) and \(\Delta_h\),
and \eqref{eq:start-spectral} with \(\beta=1,2\)
for the nonlinear term gives
\[
\begin{aligned}
\norm{\phi_h^1}
&\le \norm{\phi_h^0}
+\varepsilon^{-1}\dt^{1/2}\norm{G'(\phi_h^0)},\\
\norm{\Delta_h\phi_h^1}
&\le \norm{\Delta_h\phi_h^0}
+\varepsilon^{-2}\norm{G'(\phi_h^0)}.
\end{aligned}
\]
Both right-hand sides are bounded independently
of \(h\) and \(\dt\).
\end{proof}

Combining \eqref{eq:start-order} with the projection estimate \eqref{eq:rho} gives the following error bound for the phase field at the first time level.
\[
 \norm{\phi_h^1-\phi(t_1)}_{H^s}
 \le C_T(h^{k+1-s}+\dt^2),\qquad s=0,1 .
\]

For \(j=0,1\), \eqref{eq:dh} and \eqref{eq:start-bounds} imply \(\norm{\nabla\phi_h^j}^2=-(\Delta_h\phi_h^j,\phi_h^j)\le C_T\). The embedding \(H^1(\Omega)\hookrightarrow L^4(\Omega)\) and the quartic growth of \(F\) then give \(\Etil_h^1\le C_T\) in \eqref{eq:eh}.

\begin{remark}[Chemical potential error at the startup level]
\label{rem:startup-mu}
Eliminating \(\theta_\phi^1=\dt(\Delta_h\theta_\mu^1+P_h R_1)\) from \eqref{eq:start-weak-err} gives
\[
\theta_\mu^1
=S_{1,h}P_h Z_1+\dt S_{1,h}(\lambda I-\varepsilon^2\Delta_h)P_h R_1.
\]
By Lemma \ref{lem:start-spectral} and the stability of \(P_h\),
\[
\norm{\theta_\mu^1}_{H^\ell}
\le C\norm{Z_1}_{H^\ell}
 +C_{\varepsilon,\lambda}(\dt+\dt^{1/2})\norm{R_1}_{H^\ell},
\qquad \ell=0,1.
\]
Combining \eqref{eq:R1}--\eqref{eq:Z1t} with the projection estimate \eqref{eq:rho-mu}, we conclude that
\[
\norm{\mu_h^1-\mu(t_1)}_{H^\ell}
\le C_T(h^{k+1-\ell}+\dt),\qquad \ell=0,1.
\]
If the first time level is included in the discrete
time \(L^2(H^\ell)\) norm, its contribution is at most
\(C_T(\dt^{1/2}h^{k+1-\ell}+\dt^{3/2})\).
The second-order temporal estimates for \(\mu\)
in Section~\ref{Section4} cover the BDF2 levels
\(t_2,\ldots,t_N\).
\end{remark}

\section{Error estimates for the BDF2 scheme}
\label{Section4}

Starting from the bounds at \(t_0\) and \(t_1\),
we first establish uniform estimates for the discrete
phase-field variable. These control the extrapolated
cubic term in the BDF2 error equations. We then
estimate the scalar correction and use it to derive
the error bounds for the phase-field variable
and the chemical potential variable.

\subsection{\texorpdfstring
{A priori bounds via resolvent-based BDF2 solution operators}
{A priori bounds via resolvent-based BDF2 solution operators}}
\label{sec:stability}

The relaxed energy bounds the corrected
phase-field variable in \(H^1(\Omega)\).
We use this bound to estimate the forcing in the
BDF2 recurrence.

\begin{lemma}[Uniform \(H^1\) bound for the
corrected phase-field variable]
\label{lem:barH1}
Let \(m_0=|\Omega|^{-1}(\phi_0,1)\).
If \(\Etil_h^1\le M\) uniformly in \(h\) and \(\dt\), then
\[
\max_{1\le n\le N}\norm{\bar\phi_h^n}_{H^1}
\le C_{M,\varepsilon,C_0,\Omega,m_0}.
\]
\end{lemma}

\begin{proof}
For \(n\ge1\), Theorem~\ref{thm:energy} gives
\[
0<\xi_h^n=\frac{\Ehat_h^n}{\Etil_h^n}\le1,
\qquad
\Ehat_h^n\le\Etil_h^1\le M.
\]
The gradient term in \eqref{eq:eh} and the
nonnegativity of \(F\) give
\[
\Etil_h^n\ge C_0+
\frac{\varepsilon^2}{4}\norm{\nabla\phi_h^n}^2.
\]
Since $\bar\phi_h^n=\xi_h^n\phi_h^n$, we obtain
\[
\begin{aligned}
\norm{\nabla\bar\phi_h^n}^2
=(\xi_h^n)^2\norm{\nabla\phi_h^n}^2\le \frac{4}{\varepsilon^2}
       (\xi_h^n)^2\Etil_h^n=\frac{4}{\varepsilon^2}\xi_h^n\Ehat_h^n\le \frac{4M}{\varepsilon^2}.
\end{aligned}
\]
By the mass conservation property in
Theorem~\ref{thm:mass}, we have
\[
\frac{1}{|\Omega|}(\bar\phi_h^n,1)
=\frac{\xi_h^n}{|\Omega|}(\phi_h^n,1)
=\xi_h^n m_0.
\]
Since \(0<\xi_h^n\le1\), the Poincaré--Wirtinger
inequality yields
\[
\norm{\bar\phi_h^n}
\le C_\Omega\norm{\nabla\bar\phi_h^n}
+|\Omega|^{1/2}|m_0|.
\]
Combining the above estimates completes the proof.
\end{proof}

Under the assumptions of Lemma~\ref{lem:start},
the bounds in \eqref{eq:start-bounds}, together
with the identity
\[
\norm{\nabla\phi_h^j}^2
=-(\Delta_h\phi_h^j,\phi_h^j)
\le\norm{\Delta_h\phi_h^j}\norm{\phi_h^j},
\qquad j=0,1,
\]
give
\[
\norm{\phi_h^0}_{H^1}
+\norm{\phi_h^1}_{H^1}\le C_T.
\]
Consequently, by the definition of the discrete
energy in \eqref{eq:eh}, the quartic growth of $F$,
and the embedding $H^1(\Omega)\hookrightarrow L^4(\Omega)$,
we have $\Etil_h^1\le C_T$.
Moreover, since $\bar\phi_h^0=\phi_h^0$, it follows that
$\norm{\bar\phi_h^0}_{H^1}\le C_T$.
Applying Lemma~\ref{lem:barH1}, we obtain
\[
\max_{0\le n\le N}\norm{\bar\phi_h^n}_{H^1}
\le C_T.
\]
Recalling that
$\psi_h^j=2\bar\phi_h^{j-1}-\bar\phi_h^{j-2}$,
we further obtain
\[
\norm{\psi_h^j}_{H^1}
\le 2\norm{\bar\phi_h^{j-1}}_{H^1}
+\norm{\bar\phi_h^{j-2}}_{H^1}
\le C_T,\qquad 2\le j\le N.
\]
The cubic growth in \eqref{eq:split} and the
embedding \(H^1(\Omega)\hookrightarrow L^6(\Omega)\)
imply
\begin{equation}\label{eq:forcing-l2}
\norm{G'(\psi_h^j)}
\le \norm{\psi_h^j}_{L^6}^3
+(1+\lambda)\norm{\psi_h^j}
\le C_T,\qquad 2\le j\le N.
\end{equation}

\begin{lemma}[\(L^2\) stability of the
discrete phase-field variable]
\label{lem:l2stable}
Under the assumptions of Lemma \ref{lem:start},
\begin{equation}\label{eq:l2stable}
\begin{aligned}
&\max_{0\le m\le N}\norm{\phi_h^m}^2
 +\sum_{n=1}^{N-1}\norm{\phi_h^{n+1}-2\phi_h^n+\phi_h^{n-1}}^2\\
&\quad{}+\dt\sum_{n=1}^{N-1}
 \left(\norm{\Delta_h\phi_h^{n+1}}^2
       +\norm{\nabla\phi_h^{n+1}}^2\right)\le C_T.
\end{aligned}
\end{equation}
\end{lemma}

\begin{proof}
Eliminating \(\mu_h^{n+1}\) from \eqref{eq:disc12}--\eqref{eq:disc13} gives
\begin{equation}\label{eq:mainop}
D_t\phi_h^{n+1}
=-\varepsilon^2\Delta_h^2\phi_h^{n+1}
 +\lambda\Delta_h\phi_h^{n+1}+\Delta_h P_hG'(\psi_h^{n+1}).
\end{equation}

Taking the $L^2$ inner product of the discrete phase equation with $\phi_h^{n+1}$, we obtain
\[
(D_t\phi_h^{n+1},\phi_h^{n+1})
+\varepsilon^2\norm{\Delta_h\phi_h^{n+1}}^2
+\lambda\norm{\nabla\phi_h^{n+1}}^2
=(G'(\psi_h^{n+1}),\Delta_h\phi_h^{n+1}).
\]
Here, the self-adjointness of $\Delta_h$ and the fact that
$\Delta_h\phi_h^{n+1}\in V_h$ give
\[
(\Delta_h P_hG'(\psi_h^{n+1}),\phi_h^{n+1})
=(P_hG'(\psi_h^{n+1}),\Delta_h\phi_h^{n+1})
=(G'(\psi_h^{n+1}),\Delta_h\phi_h^{n+1}).
\]
Applying Young's inequality to the right-hand side yields
\[
(D_t\phi_h^{n+1},\phi_h^{n+1})
+\tfrac{\varepsilon^2}{2}\norm{\Delta_h\phi_h^{n+1}}^2
+\lambda\norm{\nabla\phi_h^{n+1}}^2
\le \tfrac{1}{2\varepsilon^2}\norm{G'(\psi_h^{n+1})}^2.
\]

Multiplying by \(4\dt\), applying \eqref{eq:bdf-identity}, and summing up to \(m-1\), we obtain, for \(2\le m\le N\),
\begin{align*}
&\norm{\phi_h^m}^2+\norm{2\phi_h^m-\phi_h^{m-1}}^2
 +\sum_{n=1}^{m-1}\norm{\phi_h^{n+1}-2\phi_h^n+\phi_h^{n-1}}^2\\
&\quad+\dt\sum_{n=1}^{m-1}
 \bigl(2\varepsilon^2\norm{\Delta_h\phi_h^{n+1}}^2
       +4\lambda\norm{\nabla\phi_h^{n+1}}^2\bigr)\\
&\le \norm{\phi_h^1}^2+\norm{2\phi_h^1-\phi_h^0}^2+
 \frac{2\dt}{\varepsilon^2}\sum_{n=1}^{m-1}\norm{G'(\psi_h^{n+1})}^2
 \le C_T,
\end{align*}
where the last inequality follows from \eqref{eq:start-bounds} and \eqref{eq:forcing-l2}. Taking \(m=N\) bounds both sums in \eqref{eq:l2stable}, and \eqref{eq:start-bounds} covers \(m=0,1\).
\end{proof}

To obtain a uniform $L^\infty$ bound for the discrete phase-field variable, we combine the preceding estimates with a discrete Duhamel formula and smoothing estimates for the BDF2 solution operators constructed from the discrete resolvent. The estimates will be derived directly from the decay of the associated scalar rational functions, using the spectral decomposition of $L_h$. For \(z\ge0\), set
\[
 a(z)=\frac4{3+2z},\qquad b(z)=-\frac1{3+2z},\qquad
 s(z)=\frac2{3+2z}.
\]
The function \(s\) defines the scaled resolvent associated with the BDF2 step:
\[
 S_{2,h}=s(\dt L_h)=\left(\tfrac32 I+\dt L_h\right)^{-1}
 =\dt^{-1}\mathcal R_h\left(\tfrac{3}{2\dt}\right).
\]
In particular, \(a(\dt L_h)=2S_{2,h}\) and \(b(\dt L_h)=-\tfrac12 S_{2,h}\). With \(g_h^j=P_hG'(\psi_h^j)\), equation \eqref{eq:mainop} reads
\begin{equation}\label{eq:bdf-rec}
\phi_h^{n+1}=a(\dt L_h)\phi_h^n+b(\dt L_h)\phi_h^{n-1}
               +\dt S_{2,h}\Delta_h g_h^{n+1},
\qquad 1\le n\le N-1 .
\end{equation}

Define \(h_{-1}=0\), \(h_0=1\), and \(h_m(z)=a(z)h_{m-1}(z)+b(z)h_{m-2}(z)\) for \(m\ge1\).
Set \(H_m=h_m(\dt L_h)\) and \(K_m=S_{2,h}H_m\). The operators \(H_m\) govern the homogeneous recurrence, whereas \(K_m\) are the discrete convolution operators for the forcing term. Since
\[
 H_m=2S_{2,h}H_{m-1}-\tfrac12S_{2,h}H_{m-2},
 \qquad m\ge1,
\]
with \(H_{-1}=0\) and \(H_0=I\), both \(H_m\) and \(K_m\) are polynomials in the scaled resolvent \(S_{2,h}\). The discrete Duhamel formula associated with
the BDF2 recurrence \eqref{eq:bdf-rec} is given by
\begin{equation}\label{eq:duhamel}
\phi_h^n
=H_{n-1}\phi_h^1+b(\dt L_h)H_{n-2}\phi_h^0
 +\dt\sum_{j=2}^n K_{n-j}\Delta_h g_h^j,
\qquad 2\le n\le N.
\end{equation}
At \(n=1\), the sum in \eqref{eq:duhamel} is empty, and the formula reduces to \(\phi_h^1\) since \(H_0=I\) and \(H_{-1}=0\). For subsequent levels the two initial data terms satisfy the homogeneous recurrence. A forcing term at level \(j\) enters with \(K_0=S_{2,h}\). Its coefficient at level \(n+1\) is \(a(\dt L_h)K_{n-j}+b(\dt L_h)K_{n-1-j}=K_{n+1-j}\) for \(2\le j\le n\), with \(K_{-1}=0\) when \(j=n\). This proves \eqref{eq:duhamel} by induction, with \(H_1=a(\dt L_h)\) at the first BDF2 step.

The following lemma establishes stability and smoothing estimates for these resolvent-based solution operators. For related smoothing estimates for multistep backward difference methods, see \cite{Yan2005,Beale2009}.

\begin{lemma}[Stability and smoothing estimates for the BDF2 solution operators]
\label{lem:bdf-spectral}
For every integer \(m\ge0\) and \(0\le\beta\le2\),
\begin{equation}\label{eq:bdf-spectral}
\opnorm{H_m}\le C,\qquad
\opnorm{(-\Delta_h)^\beta K_m}
\le C_{\varepsilon,\beta}\bigl((m+1)\dt\bigr)^{-\beta/2},
\end{equation}
uniformly in \(h,\dt\), and \(m\).
Here \((-\Delta_h)^0=I\).
Both operators commute with the spectral powers of
\(-\Delta_h\).
\end{lemma}

\begin{proof}
Let \(\kappa\) be an eigenvalue of \(-\Delta_h\)
and set \(z=\dt(\varepsilon^2\kappa^2+\lambda\kappa)\).
On the corresponding eigenspace, \(H_m\) and \(K_m\)
act by multiplication by \(h_m(z)\) and \(s(z)h_m(z)\),
respectively.
We first estimate these scalar factors.

The characteristic equation associated with the recurrence
\[
 h_m(z)=a(z)h_{m-1}(z)+b(z)h_{m-2}(z)
\]
is
\[
 q^2-a(z)q-b(z)=0,
\]
or equivalently,
\[
 (3+2z)q^2-4q+1=0.
\]
Solving this quadratic equation yields the characteristic roots
\[
 q_\pm=\frac{2\pm\sqrt{1-2z}}{3+2z}.
\]
For distinct roots, using the initial conditions
\(h_{-1}=0\) and \(h_0=1\), we obtain
\[
h_m(z)=\frac{q_+^{m+1}-q_-^{m+1}}{q_+-q_-}
      =\sum_{j=0}^m q_+^{m-j}q_-^j.
\]
The sum also holds at \(z=1/2\), where
\(h_m=(m+1)2^{-m}\).

For \(0\le z\le1/4\), the roots are real and positive,
\(q_+-q_-\ge2\sqrt2/7\), and
\[
 q_+\le\frac{3-z}{3+2z}
      =1-\frac{3z}{3+2z}\le e^{-6z/7}.
\]
The quotient formula gives
\[
 |h_m(z)|\le C e^{-6(m+1)z/7}.
\]
On \([1/4,1/2]\), the same bound
\(q_+\le(3-z)/(3+2z)\) gives \(q_+\le11/14\).
For \(z>1/2\), the roots are complex conjugates
of modulus \((3+2z)^{-1/2}\le1/2\).
Thus on \([1/4,1]\) the sum formula gives
\[
 |h_m(z)|\le(m+1)(11/14)^m.
\]
Combining these bounds yields, for some \(c>0\),
\[
 |h_m(z)|\le C e^{-c(m+1)z},
 \qquad 0\le z\le1.
\]

For \(z\ge1\), the same sum gives
\[
 |h_m(z)|\le(m+1)(3+2z)^{-m/2}
 \le(m+1)5^{-m/2}
\]
and
\begin{equation}\label{eq:high}
 |s(z)h_m(z)|\le 2(m+1)(3+2z)^{-1-m/2}.
\end{equation}

The above estimates imply that $h_m(z)$ is uniformly
bounded for all $z\ge0$ and $m\ge0$.
Consequently, by the spectral decomposition of
$-\Delta_h$, we obtain
\[
 \opnorm{H_m}\le C.
\]
To estimate the multiplier $\kappa^\beta s(z)h_m(z)$
of $(-\Delta_h)^\beta K_m$, we use
$z=\dt(\varepsilon^2\kappa^2+\lambda\kappa)$
and $\lambda>0$ to obtain
\[
 \kappa^\beta
 \le\varepsilon^{-\beta}\dt^{-\beta/2}z^{\beta/2},
 \qquad 0\le\beta\le2,
\]
where the zeroth power is understood to be one.
It therefore remains to estimate
$z^{\beta/2}|s(z)h_m(z)|$.

For \(0\le z\le1\), \(s(z)\le2/3\) and the function
\(y^{\beta/2}e^{-cy}\) is bounded on \([0,\infty)\).
Consequently,
\[
\begin{aligned}
 z^{\beta/2}|s(z)h_m(z)|
 \le C z^{\beta/2}e^{-c(m+1)z}\le C_\beta(m+1)^{-\beta/2}.
\end{aligned}
\]
For \(z\ge1\), we have
\(2z^{\beta/2}\le 3+2z\), since \(\beta\le2\).
Hence \eqref{eq:high} gives the same bound through
\[
 z^{\beta/2}|s(z)h_m(z)|
 \le (m+1)5^{-m/2}
 \le C_\beta(m+1)^{-\beta/2}.
\]

Combining the estimates for $0\le z\le1$ and $z\ge1$,
we obtain
\[
\begin{aligned}
 \kappa^\beta|s(z)h_m(z)|
 \le\varepsilon^{-\beta}\dt^{-\beta/2}
      z^{\beta/2}|s(z)h_m(z)|\le C_{\varepsilon,\beta}
      \bigl((m+1)\dt\bigr)^{-\beta/2}.
\end{aligned}
\]
Taking the maximum of the multiplier moduli over
the $L^2$-orthonormal eigenbasis of $-\Delta_h$ gives
\[
 \opnorm{(-\Delta_h)^\beta K_m}
 \le C_{\varepsilon,\beta}
      \bigl((m+1)\dt\bigr)^{-\beta/2}.
\]
This proves \eqref{eq:bdf-spectral}.
The same diagonalization gives the commutation property.
\end{proof}

\begin{lemma}[Uniform bounds for the phase-field variables]
\label{lem:linfty}
Under the assumptions of Lemma~\ref{lem:start},
\begin{equation}\label{eq:linfty}
\max_{0\le n\le N}
\bigl(\norm{\phi_h^n}_{L^\infty}
     +\norm{\bar\phi_h^n}_{L^\infty}
     +\norm{\Delta_h\phi_h^n}\bigr)\le C_T .
\end{equation}
\end{lemma}

\begin{proof}
Consider the two initial-data terms in \eqref{eq:duhamel}.
Since $|b(z)|\le1/3$ and $H_m$ is uniformly bounded
by \eqref{eq:bdf-spectral}, we obtain
\[
\begin{aligned}
\norm{H_{n-1}\phi_h^1}
+\norm{b(\dt L_h)H_{n-2}\phi_h^0}\le C
\bigl(\norm{\phi_h^1}+\norm{\phi_h^0}\bigr)
\le C_T.
\end{aligned}
\]
By the commutativity of these operators with $\Delta_h$,
we similarly have
\[
\begin{aligned}
\norm{\Delta_h H_{n-1}\phi_h^1}
+\norm{\Delta_h b(\dt L_h)H_{n-2}\phi_h^0}\le C
\bigl(\norm{\Delta_h\phi_h^1}
+\norm{\Delta_h\phi_h^0}\bigr)
\le C_T.
\end{aligned}
\]
Here we have used \eqref{eq:start-bounds}.
The discrete Sobolev inequality \eqref{eq:dsob}
therefore bounds both initial-data terms uniformly
in $L^\infty(\Omega)$.

For a summand of the convolution in \eqref{eq:duhamel},
write \(v=K_{n-j}\Delta_h g_h^j\) and
\(\tau=(n-j+1)\dt\).
Orthogonality of \(P_h\) and \eqref{eq:forcing-l2}
give \(\norm{g_h^j}\le C_T\).
Applying \eqref{eq:bdf-spectral} with \(\beta=1,2\),
respectively, yields
\[
 \norm{v}\le C_T\tau^{-1/2},\qquad
 \norm{\Delta_h v}\le C_T\tau^{-1}.
\]
Since \(\tau\le T\), the discrete Sobolev inequality
\eqref{eq:dsob} gives
\[
\begin{aligned}
\norm{v}_{L^\infty}
&\le C\norm{v}^{1-d/4}
 \bigl(\norm{v}+\norm{\Delta_hv}\bigr)^{d/4}\\
&\le C_T(\tau^{-1/2})^{1-d/4}
 (\tau^{-1/2}+\tau^{-1})^{d/4}\le C_T\tau^{-(4+d)/8}.
\end{aligned}
\]

For \(d=2,3\), the exponent \((4+d)/8\) is less than 1.
For any \(0<\gamma<1\), monotonicity of \(s^{-\gamma}\)
gives
\[
 \dt\sum_{\ell=1}^{n-1}(\ell\dt)^{-\gamma}
 \le \int_0^{(n-1)\dt}s^{-\gamma}\,\dd s
 \le T^{1-\gamma}/(1-\gamma).
\]
Combining the bounds for the initial-data terms
with the convolution estimate in \eqref{eq:duhamel}
and taking $\gamma=(4+d)/8$, we obtain
\[
\begin{aligned}
\norm{\phi_h^n}_{L^\infty}
\le C_T+C_T\dt\sum_{j=2}^{n}
 \bigl((n-j+1)\dt\bigr)^{-(4+d)/8}\le C_T,\qquad 2\le n\le N.
\end{aligned}
\]
At levels \(0,1\) this follows from \eqref{eq:start-bounds}
and \eqref{eq:dsob}.

Since $0<\xi_h^n\le1$, we have
\[
\norm{\bar\phi_h^n}_{L^\infty}
=\xi_h^n\norm{\phi_h^n}_{L^\infty}
\le\norm{\phi_h^n}_{L^\infty}
\le C_T,\qquad 0\le n\le N.
\]
Consequently,
\[
\begin{aligned}
\norm{\psi_h^j}_{L^\infty}
&\le 2\norm{\bar\phi_h^{j-1}}_{L^\infty}
+\norm{\bar\phi_h^{j-2}}_{L^\infty}\\
&\le C_T,\qquad 2\le j\le N.
\end{aligned}
\]
We can now differentiate the nonlinear term.
The \(H^1\) bound for \(\psi_h^j\), the chain rule,
and the \(H^1\) stability of \(P_h\) give
\[
\begin{aligned}
\norm{(-\Delta_h)^{1/2}g_h^j}
&=\norm{\nabla g_h^j}\le C\norm{G'(\psi_h^j)}_{H^1}\\
&\le C\bigl(\norm{G'(\psi_h^j)}
+\norm{G''(\psi_h^j)}_{L^\infty}
 \norm{\nabla\psi_h^j}\bigr)\le C_T.
\end{aligned}
\]

Applying \(\Delta_h\) to \eqref{eq:duhamel} and using
\(\Delta_h^2 K_m
=(-\Delta_h)^{3/2}K_m(-\Delta_h)^{1/2}\),
we obtain from \eqref{eq:bdf-spectral} with \(\beta=3/2\)
\[
\begin{aligned}
\norm{\Delta_h\phi_h^n}
&\le C_T+\dt\sum_{j=2}^{n}
 \norm{\Delta_h^2K_{n-j}g_h^j}\\
&\le C_T+C_T\dt\sum_{j=2}^{n}
 \bigl((n-j+1)\dt\bigr)^{-3/4}
 \norm{(-\Delta_h)^{1/2}g_h^j}\\
&\le C_T+C_T\dt\sum_{j=2}^{n}
 \bigl((n-j+1)\dt\bigr)^{-3/4}\\
&\le C_T,\qquad 2\le n\le N.
\end{aligned}
\]
The last inequality follows from the preceding
summation estimate with $\gamma=3/4$.
Estimate \eqref{eq:start-bounds} supplies the remaining
levels \(0,1\).
Combining the above estimates proves \eqref{eq:linfty}.
\end{proof}

Estimates \eqref{eq:l2stable} and \eqref{eq:linfty} give
\(\norm{\nabla\phi_h^n}^2=(-\Delta_h\phi_h^n,\phi_h^n)
\le \norm{\Delta_h\phi_h^n}\norm{\phi_h^n}\le C_T\). In particular,
\begin{equation}\label{eq:phiH1}
\max_{0\le n\le N}\norm{\phi_h^n}_{H^1}\le C_T .
\end{equation}

To estimate the chemical potential variable, test \eqref{eq:scheme-mass} with
\(\mu_h^{n+1}-g_h^{n+1}\) and \eqref{eq:scheme-mu} with
\(D_t\phi_h^{n+1}\). Since
\((G'(\psi_h^{n+1}),D_t\phi_h^{n+1})
=(g_h^{n+1},D_t\phi_h^{n+1})\), Young's inequality gives
\[
 \varepsilon^2(D_t\nabla\phi_h^{n+1},\nabla\phi_h^{n+1})
 +\lambda(D_t\phi_h^{n+1},\phi_h^{n+1})
 +\tfrac12\norm{\nabla\mu_h^{n+1}}^2
 \le \tfrac12\norm{\nabla g_h^{n+1}}^2 .
\]
Multiply by \(4\dt\), apply \eqref{eq:bdf-identity} to the first two terms, and sum over the BDF2 levels. The \(H^1\) bounds at levels \(0,1\) control the initial terms, and \(\norm{\nabla g_h^{n+1}}\le C_T\) bounds the sum on the right. Discarding the nonnegative terminal terms and squared second differences yields
\begin{equation}\label{eq:mu-gradient-stability}
\dt\sum_{n=1}^{N-1}\norm{\nabla\mu_h^{n+1}}^2\le C_T .
\end{equation}

\subsection{BDF2 error equations and residual estimates}

Write \(\phi^j=\phi(t_j)\) and \((R_h\phi)^j=R_h\phi^j\). Subtract the weak equations \eqref{eq:weak} at \(t_{n+1}\) from \eqref{eq:scheme}, using \eqref{eq:split} for the nonlinear term. The two gradient terms involving the projection errors vanish by Ritz orthogonality. For \(1\le n\le N-1\) and all \(v_h,w_h\in V_h\), the remaining terms satisfy
\begin{subequations}\label{eq:bdf-weak-err}
\begin{align}
(D_t\theta_\phi^{n+1},v_h)
+(\nabla\theta_\mu^{n+1},\nabla v_h)
&=(R_2^{n+1},v_h),\label{eq:bdf-weak1}\\
(\theta_\mu^{n+1},w_h)
-\varepsilon^2(\nabla\theta_\phi^{n+1},\nabla w_h)
-\lambda(\theta_\phi^{n+1},w_h)
&=(Z_2^{n+1},w_h),\label{eq:bdf-weak2}
\end{align}
\end{subequations}
where
\[
\begin{aligned}
R_2^{n+1}
&=\phi_t(t_{n+1})-D_t(R_h\phi)^{n+1},\\
Z_2^{n+1}
&=G'(\psi_h^{n+1})-G'(\phi^{n+1})
  +\lambda\rho_\phi^{n+1}-\rho_\mu^{n+1}.
\end{aligned}
\]
In operator form, \eqref{eq:bdf-weak-err} reads
\[
\begin{aligned}
D_t\theta_\phi^{n+1}-\Delta_h\theta_\mu^{n+1}
&=P_hR_2^{n+1},\\
\theta_\mu^{n+1}
&=-\varepsilon^2\Delta_h\theta_\phi^{n+1}
  +\lambda\theta_\phi^{n+1}+P_hZ_2^{n+1}.
\end{aligned}
\]
Eliminating \(\theta_\mu^{n+1}\) gives
\begin{equation}\label{eq:err-op}
D_t\theta_\phi^{n+1}+\varepsilon^2\Delta_h^2\theta_\phi^{n+1}
-\lambda\Delta_h\theta_\phi^{n+1}
=\Delta_hP_hZ_2^{n+1}+P_hR_2^{n+1}.
\end{equation}

\begin{lemma}[Residual estimates]\label{lem:res}
Suppose that \eqref{eq:reg} and the hypotheses of
Lemma~\ref{lem:linfty} hold.
For \(1\le n\le N-1\) and \(s=0,1\),
\begin{align}
\norm{R_2^{n+1}}_{H^s}
&\le C_T(h^{k+1-s}+\dt^2),\label{eq:R2}\\
\norm{Z_2^{n+1}}_{H^s}
&\le C_T\bigl(
\norm{\theta_\phi^n}_{H^s}
+\norm{\theta_\phi^{n-1}}_{H^s}
+|r_h^n|+|r_h^{n-1}|
+h^{k+1-s}+\dt^2\bigr).
\label{eq:Z2}
\end{align}
\end{lemma}

\begin{proof}
Split the first residual into the BDF2 truncation error
and the Ritz projection error,
\[
R_2^{n+1}
=\phi_t(t_{n+1})-D_t\phi^{n+1}-D_t\rho_\phi^{n+1}.
\]
Taylor's formula about \(t_{n+1}\) gives
\[
\begin{aligned}
&\phi_t(t_{n+1})-D_t\phi^{n+1}\\
&\quad=\frac{1}{4\dt}\biggl[
\int_{t_{n-1}}^{t_{n+1}}
(\tau-t_{n-1})^2\phi_{ttt}(\tau)\,\dd\tau-4\int_{t_n}^{t_{n+1}}
(\tau-t_n)^2\phi_{ttt}(\tau)\,\dd\tau
\biggr].
\end{aligned}
\]
Integrating the scalar weights gives
\[
\begin{aligned}
\norm{\phi_t(t_{n+1})-D_t\phi^{n+1}}_{H^s}
\le \dt^2
\norm{\phi_{ttt}}_{L^\infty(t_{n-1},t_{n+1};H^s)}\le C_T\dt^2.
\end{aligned}
\]
For the projection term, write
\[
D_t\rho_\phi^{n+1}
=\frac{R_h-I}{2\dt}
\left(3\int_{t_n}^{t_{n+1}}\phi_t(\tau)\,\dd\tau
       -\int_{t_{n-1}}^{t_n}\phi_t(\tau)\,\dd\tau\right).
\]
Estimate \eqref{eq:ritz-approx} applied to \(\phi_t\)
bounds this term by \(C_T h^{k+1-s}\) in \(H^s\),
which proves \eqref{eq:R2}.

For the nonlinear residual, expand the two corrected values
in \(\psi_h^{n+1}\) to obtain
\begin{align*}
\psi_h^{n+1}-\phi^{n+1}
={}&2\theta_\phi^n-\theta_\phi^{n-1}
  +2\rho_\phi^n-\rho_\phi^{n-1}\\
&+2\phi^n-\phi^{n-1}-\phi^{n+1}\\
&+2(\bar\phi_h^n-\phi_h^n)
  -(\bar\phi_h^{n-1}-\phi_h^{n-1}).
\end{align*}
The second difference of the exact solution satisfies
\[
\norm{2\phi^n-\phi^{n-1}-\phi^{n+1}}_{H^s}
\le \dt^2
\norm{\phi_{tt}}_{L^\infty(t_{n-1},t_{n+1};H^s)}.
\]
For \(j\ge1\), the bound \(\Etil_h^j\ge C_0\)
and \eqref{eq:phiH1} give
\[
\norm{\bar\phi_h^j-\phi_h^j}_{H^s}
=\frac{|r_h^j|}{\Etil_h^j}\norm{\phi_h^j}_{H^s}
\le C_T|r_h^j|.
\]
At \(j=0\) both sides vanish.
Inserting these estimates and \eqref{eq:rho}
into the expansion gives
\begin{equation}\label{eq:psi-consistency}
\begin{aligned}
\norm{\psi_h^{n+1}-\phi^{n+1}}_{H^s}
&\le C_T\left(\norm{\theta_\phi^n}_{H^s}
+\norm{\theta_\phi^{n-1}}_{H^s}\right.\\
&\qquad\left.
+|r_h^n|+|r_h^{n-1}|+h^{k+1-s}+\dt^2\right).
\end{aligned}
\end{equation}

Let \(u=\psi_h^{n+1}\) and \(v=\phi^{n+1}\).
The uniform \(L^\infty\) bounds established in the proof
of Lemma~\ref{lem:linfty}, together with \eqref{eq:reg},
ensure that the ranges of \(u\) and \(v\) lie in a common
bounded interval.
On this interval, \(G''\) is bounded and Lipschitz,
so \(\norm{G'(u)-G'(v)}\le C_T\norm{u-v}\).
For the gradient,
\[
\nabla[G'(u)-G'(v)]
=G''(u)\nabla(u-v)+[G''(u)-G''(v)]\nabla v.
\]
Since \(\norm{\nabla v}_{L^\infty}\le C_T\)
at every time node by the regularity discussion
following \eqref{eq:reg},
we obtain
\[
\begin{aligned}
\norm{\nabla[G'(u)-G'(v)]}
\le C_T\bigl(\norm{\nabla(u-v)}+\norm{u-v}\bigr)\le C_T\norm{u-v}_{H^1}.
\end{aligned}
\]
Consequently,
\[
\norm{G'(u)-G'(v)}_{H^s}
\le C_T\norm{u-v}_{H^s},\qquad s=0,1.
\]
This estimate, together with
\eqref{eq:psi-consistency} and the projection estimates
\eqref{eq:rho}--\eqref{eq:rho-mu}, proves \eqref{eq:Z2}.
\end{proof}
\subsection{Energy comparison and the auxiliary-variable error}\label{sec:energy-comparison}

The potential term in \(E_h^n\) is evaluated at \((3\phi_h^n-\phi_h^{n-1})/2\). The corresponding extrapolation
of the exact solution approximates \(\phi(t_{n+1/2})\) to second order, where \(t_{n+1/2}=t_n+\dt/2\). We therefore compare the energies at this time. Our assumption \(T+\dt/2\le T_*\) covers the last comparison at \(n=N\). Let
\[
M_n=\max_{0\le j\le n}\norm{\theta_\phi^j},
\qquad 0\le n\le N.
\]

\begin{lemma}[Energy approximation estimate]
\label{lem:hist}
Under the hypotheses of Lemma \ref{lem:res},
for \(1\le n\le N\),
\begin{equation}\label{eq:hist-err}
\left|E_h^n-E\bigl(\phi(t_{n+1/2})\bigr)\right|
\le C_T(h^{k+1}+\dt^2+M_n).
\end{equation}
\end{lemma}

\begin{proof}
Recalling that \(u_h^n=(3\phi_h^n-\phi_h^{n-1})/2\),
the parallelogram identity gives
\[
\begin{aligned}
\frac{\varepsilon^2}{4}
\left(
\norm{\nabla\phi_h^n}^2
+\norm{\nabla(2\phi_h^n-\phi_h^{n-1})}^2
\right)=\frac{\varepsilon^2}{2}
\norm{\nabla u_h^n}^2
+\frac{\varepsilon^2}{8}
\norm{\nabla(\phi_h^n-\phi_h^{n-1})}^2.
\end{aligned}
\]
Adding the potential energy
\(\int_\Omega F(u_h^n)\,\dd x\)
and recalling \eqref{eq:eh}, we obtain
\begin{equation}\label{eq:eh-decomp}
E_h^n
=E(u_h^n)
+\frac{\varepsilon^2}{8}
 \norm{\nabla(\phi_h^n-\phi_h^{n-1})}^2.
\end{equation}

To compare \(u_h^n\) with \(\phi(t_{n+1/2})\),
write
\[
\begin{aligned}
u_h^n-\phi(t_{n+1/2})
={}&\frac{3\theta_\phi^n-\theta_\phi^{n-1}}{2}
 +(R_h-I)\frac{3\phi^n-\phi^{n-1}}{2}+\frac{3\phi^n-\phi^{n-1}}{2}
 -\phi(t_{n+1/2}).
\end{aligned}
\]
The first term has \(L^2\) norm at most \(2M_n\).
For \(s=0,1\), the second term has \(H^s\) norm
at most \(C_T h^{k+1-s}\) by \eqref{eq:ritz-approx}.
For the last term, the Taylor formula on
\([t_{n-1},t_{n+1/2}]\) about \(t_n\) gives
\[
\begin{aligned}
\left\|\frac{3\phi^n-\phi^{n-1}}{2}
-\phi(t_{n+1/2})\right\|_{H^s}\le C\dt^2
\norm{\phi_{tt}}_{L^\infty(t_{n-1},t_{n+1/2};H^s)}.
\end{aligned}
\]
In particular,
\begin{equation}\label{eq:hist-l2}
\norm{u_h^n-\phi(t_{n+1/2})}
\le C_T(h^{k+1}+\dt^2+M_n).
\end{equation}

By \eqref{eq:commute-ritz}, Lemma~\ref{lem:linfty}
and \eqref{eq:reg},
\begin{equation}\label{eq:err-lap-uniform}
\norm{\Delta_h\theta_\phi^j}
\le \norm{\Delta_h\phi_h^j}
+\norm{P_h\Delta\phi(t_j)}
\le C_T,\qquad 0\le j\le N.
\end{equation}
For \(\eta=(3\theta_\phi^n-\theta_\phi^{n-1})/2\)
we thus have \(\norm{\Delta_h\eta}\le C_T\)
and \(\norm{\eta}\le 2M_n\).
It follows from \eqref{eq:dh} that
\[
\norm{\nabla\eta}^2
=-(\Delta_h\eta,\eta)\le C_T M_n.
\]
Using the \(H^1\) estimates for the other two terms in
\(u_h^n-\phi(t_{n+1/2})\) then gives
\[
\norm{\nabla(u_h^n-\phi(t_{n+1/2}))}^2
\le C_T(M_n+h^{2k}+\dt^4).
\]

For the cross term in the gradient energy,
integrate by parts using
\(\partial_{\boldsymbol n}\phi(t_{n+1/2})=0\).
This yields
\[
\begin{aligned}
&\norm{\nabla u_h^n}^2
-\norm{\nabla\phi(t_{n+1/2})}^2\\
&\quad=-2\bigl(\Delta\phi(t_{n+1/2}),
u_h^n-\phi(t_{n+1/2})\bigr)+\norm{\nabla(u_h^n-\phi(t_{n+1/2}))}^2.
\end{aligned}
\]
The first term is controlled by \eqref{eq:hist-l2}
since \(\norm{\Delta\phi(t_{n+1/2})}\le C_T\).
As \(h^{2k}\le h^{k+1}\) for \(k\ge1\) and \(h\le1\),
and \(\dt^4\le T^2\dt^2\), we obtain
\begin{equation}\label{eq:hist-h1}
\left|\norm{\nabla u_h^n}^2
      -\norm{\nabla\phi(t_{n+1/2})}^2\right|
\le C_T(h^{k+1}+\dt^2+M_n).
\end{equation}

For the potential energy, Lemma~\ref{lem:linfty}
and \eqref{eq:reg} ensure that $u_h^n$ and
$\phi(t_{n+1/2})$ are uniformly bounded in
$L^\infty(\Omega)$. Since $F$ is Lipschitz continuous
on the corresponding bounded interval, we obtain
\[
\begin{aligned}
\left|\int_\Omega
[F(u_h^n)-F(\phi(t_{n+1/2}))]\,\dd x\right|&\le C_T\norm{u_h^n-\phi(t_{n+1/2})}\\
&\le C_T(h^{k+1}+\dt^2+M_n),
\end{aligned}
\]
where the last inequality follows from
\eqref{eq:hist-l2}.

It remains to bound the difference between consecutive
phase-field variables in \eqref{eq:eh-decomp}.
The exact increment contributes at most \(C_T\dt\)
to the gradient norm because \(R_h\) is stable in
the \(H^1\) semi-norm and \(\phi_t\) is bounded in \(H^1\).
For the discrete error increment,
\eqref{eq:err-lap-uniform} gives
\[
\begin{aligned}
\norm{\nabla(\phi_h^n-\phi_h^{n-1})}^2
&\le 2\norm{\nabla R_h(\phi^n-\phi^{n-1})}^2
    +2\norm{\nabla(\theta_\phi^n-\theta_\phi^{n-1})}^2\\
&\le C_T\dt^2
    +2\norm{\Delta_h(\theta_\phi^n-\theta_\phi^{n-1})}
      \norm{\theta_\phi^n-\theta_\phi^{n-1}}\\
&\le C_T(\dt^2+M_n).
\end{aligned}
\]
Substitution into \eqref{eq:eh-decomp} together with
the two energy estimates proves \eqref{eq:hist-err}.
\end{proof}

\begin{lemma}[Estimates for the auxiliary variable
and correction factor]\label{lem:r-err}
Under the hypotheses of Lemma \ref{lem:hist}, for \(1\le n\le N\), we have
\begin{equation}\label{eq:r-err}
|r_h^n|+|1-\xi_h^n|
\le C_T(h^{k+1}+\dt^2+M_n).
\end{equation}
\end{lemma}

\begin{proof}
By \eqref{eq:r-min}, \(|r_h^n|=\max_{1\le j\le n}(E_h^n-E_h^j)\). The continuous energy is nonincreasing by \eqref{eq:intro-laws}, so for
\(j\le n\),
\[
E_h^n-E_h^j
\le |E_h^n-E(\phi(t_{n+1/2}))|
    +|E_h^j-E(\phi(t_{j+1/2}))|.
\]
Taking the maximum in \(j\) and using \eqref{eq:hist-err} with \(M_j\le M_n\) gives \(|r_h^n|\le C_T(h^{k+1}+\dt^2+M_n)\). Since \(\Etil_h^n\ge C_0\), the update and its startup value give \(|1-\xi_h^n|=|r_h^n|/\Etil_h^n\le C_0^{-1}|r_h^n|\).
\end{proof}

\subsection{Optimal error estimates}

We first control the phase-field error in \(L^2(\Omega)\) together with the auxiliary variable. The resulting scalar estimate is also used in the gradient error bound.

\begin{theorem}[\(L^2\) error estimates]\label{thm:l2err}
Fix \(T>0\) and assume the spatial hypotheses of Section \ref{sec:space}. Suppose that the exact solution on \([0,T_*]\) satisfies \eqref{eq:reg}, and that \(T+\dt/2\le T_*\). Then
\begin{equation}\label{eq:l2-order}
\max_{0\le n\le N}\norm{\phi_h^n-\phi(t_n)}
+\max_{1\le n\le N}|r_h^n|
\le C_T(h^{k+1}+\dt^2).
\end{equation}
The chemical potential variable and the discrete Laplacian of the phase-field error relative to its Ritz projection satisfy
\begin{equation}\label{eq:mu-l2-order}
\left(
\dt\sum_{n=1}^{N-1}
\norm{\mu_h^{n+1}-\mu(t_{n+1})}^2
\right)^{1/2}
\le C_T(h^{k+1}+\dt^2).
\end{equation}
\begin{equation}\label{eq:l2-lap-sum}
\left(
\dt\sum_{n=1}^{N-1}
\norm{\Delta_h\theta_\phi^{n+1}}^2
\right)^{1/2}
\le C_T(h^{k+1}+\dt^2).
\end{equation}
The constant \(C_T\) is independent of \(h\) and \(\dt\).
\end{theorem}

\begin{proof}
Set \(\zeta_h^{n+1}=\theta_\mu^{n+1}-\lambda\theta_\phi^{n+1}\). Test \eqref{eq:bdf-weak1} with \(\theta_\phi^{n+1}\) and \eqref{eq:bdf-weak2} with \(\varepsilon^{-2}\zeta_h^{n+1}\). On addition, the terms involving \((\nabla\theta_\mu^{n+1}, \nabla\theta_\phi^{n+1})\) cancel, leaving
\begin{equation}\label{eq:l2-mixed}
\begin{aligned}
&(D_t\theta_\phi^{n+1},\theta_\phi^{n+1})
+\lambda\norm{\nabla\theta_\phi^{n+1}}^2
+\varepsilon^{-2}\norm{\zeta_h^{n+1}}^2\\
&\qquad=(R_2^{n+1},\theta_\phi^{n+1})
+\varepsilon^{-2}(Z_2^{n+1},\zeta_h^{n+1}).
\end{aligned}
\end{equation}
Since \(\theta_\phi^{n+1}\) has zero mean by \eqref{eq:zero-mean}, the Poincaré--Wirtinger inequality gives \(\norm{\theta_\phi^{n+1}}\le C_\Omega\norm{\nabla\theta_\phi^{n+1}}\). Young's inequality therefore bounds the right-hand side by
\[
\frac{\lambda}{2}\norm{\nabla\theta_\phi^{n+1}}^2
+\frac{1}{2\varepsilon^2}\norm{\zeta_h^{n+1}}^2
+C_{\varepsilon,\lambda,\Omega}
 \bigl(\norm{Z_2^{n+1}}^2+\norm{R_2^{n+1}}^2\bigr).
\]
After absorption, multiply by \(4\dt\) and apply the BDF2 identity
\eqref{eq:bdf-identity} to obtain
\begin{equation}\label{eq:l2-step}
\begin{aligned}
&\norm{\theta_\phi^{n+1}}^2
 +\norm{2\theta_\phi^{n+1}-\theta_\phi^n}^2
 -\norm{\theta_\phi^n}^2
 -\norm{2\theta_\phi^n-\theta_\phi^{n-1}}^2\\
&\quad+\norm{\theta_\phi^{n+1}
             -2\theta_\phi^n+\theta_\phi^{n-1}}^2
 +2\varepsilon^{-2}\dt\norm{\zeta_h^{n+1}}^2
 +2\lambda\dt\norm{\nabla\theta_\phi^{n+1}}^2\\
&\qquad\le C_{\varepsilon,\lambda,\Omega}\dt
 \bigl(\norm{Z_2^{n+1}}^2+\norm{R_2^{n+1}}^2\bigr).
\end{aligned}
\end{equation}

The dependence of \(Z_2^{n+1}\) on the scalar correction involves only earlier time levels. In fact, \eqref{eq:R2}, \eqref{eq:Z2}, and \eqref{eq:r-err}, together with \(r_h^0=0\), give
\[
\norm{Z_2^{n+1}}^2+\norm{R_2^{n+1}}^2
\le C_T\bigl(M_n^2+(h^{k+1}+\dt^2)^2\bigr).
\]
At the first step, the two squared norms contribute \(\norm{\theta_\phi^1}^2+\norm{2\theta_\phi^1-\theta_\phi^0}^2=5\norm{\theta_\phi^1}^2\) since \(\theta_\phi^0=0\). Estimate \eqref{eq:start-order} bounds this by \(C_T(h^{k+1}+\dt^2)^2\). Summing \eqref{eq:l2-step} from \(n=1\) to \(m-1\) gives, for \(1\le m\le N\),
\begin{equation}\label{eq:l2-sum}
\begin{aligned}
&\norm{\theta_\phi^m}^2+\norm{2\theta_\phi^m-\theta_\phi^{m-1}}^2
 +\sum_{n=1}^{m-1}
   \norm{\theta_\phi^{n+1}-2\theta_\phi^n+\theta_\phi^{n-1}}^2\\
&\quad+2\varepsilon^{-2}\dt\sum_{n=1}^{m-1}\norm{\zeta_h^{n+1}}^2
 +2\lambda\dt\sum_{n=1}^{m-1}\norm{\nabla\theta_\phi^{n+1}}^2\\
&\qquad\le C_T(h^{k+1}+\dt^2)^2
 +C_T\dt\sum_{n=1}^{m-1}M_n^2.
\end{aligned}
\end{equation}
The right-hand side is nondecreasing in \(m\). Taking the maximum
of \(\norm{\theta_\phi^j}^2\) over \(1\le j\le m\) and using
\(\theta_\phi^0=0\) thus gives
\[
M_m^2\le C_T(h^{k+1}+\dt^2)^2
        +C_T\dt\sum_{n=1}^{m-1}M_n^2.
\]
The discrete Gronwall inequality yields \(M_N\le C_T(h^{k+1}+\dt^2)\). The Ritz estimate \eqref{eq:rho} and Lemma~\ref{lem:r-err} then give \eqref{eq:l2-order} for the total phase-field error and \(r_h^n\), respectively.

Returning to \eqref{eq:l2-sum} with \(m=N\) also gives
\[
\left(\dt\sum_{n=1}^{N-1}\norm{\zeta_h^{n+1}}^2\right)^{1/2}
\le C_T(h^{k+1}+\dt^2).
\]
Since
\(\mu_h^{n+1}-\mu(t_{n+1})=\zeta_h^{n+1}+\lambda\theta_\phi^{n+1}+\rho_\mu^{n+1}\), the triangle inequality bounds its discrete $\ell^2(L^2)$-norm by
\[
\left(\dt\sum_{n=1}^{N-1}\norm{\zeta_h^{n+1}}^2\right)^{1/2}
+\lambda T^{1/2}M_N+T^{1/2}\max_{2\le j\le N}\norm{\rho_\mu^j}.
\]
This proves \eqref{eq:mu-l2-order} by \eqref{eq:rho-mu}. Finally, \eqref{eq:bdf-weak2} gives
\[
-\varepsilon^2\Delta_h\theta_\phi^{n+1}
=\zeta_h^{n+1}-P_hZ_2^{n+1}.
\]
The residual estimate above and \(L^2\) stability of \(P_h\) bound \(\norm{P_hZ_2^{n+1}}\) by \(C_T(h^{k+1}+\dt^2)\) at each BDF2 step. Taking the discrete \(\ell^2(L^2)\) norm now gives \eqref{eq:l2-lap-sum}.
\end{proof}

\begin{theorem}[$H^1$ error estimates]\label{thm:h1err}
Under the hypotheses of Theorem~\ref{thm:l2err},
\begin{align}
\max_{0\le n\le N}\norm{\phi_h^n-\phi(t_n)}_{H^1}
&\le C_T(h^k+\dt^2),\label{eq:h1-order}\\
\left(\dt\sum_{n=1}^{N-1}
  \norm{\mu_h^{n+1}-\mu(t_{n+1})}_{H^1}^2\right)^{1/2}
&\le C_T(h^k+\dt^2),\label{eq:mu-order}\\
\left(\dt\sum_{n=1}^{N-1}
  \norm{\Delta_h\theta_\phi^{n+1}}_{H^1}^2\right)^{1/2}
&\le C_T(h^k+\dt^2).\label{eq:h1-sum}
\end{align}
Here \(C_T\) is independent of \(h\) and \(\dt\).
\end{theorem}

\begin{proof}
Test \eqref{eq:bdf-weak1} with \(\theta_\mu^{n+1}\) and \eqref{eq:bdf-weak2} with \(D_t\theta_\phi^{n+1}\). Subtracting the second equality from the first gives
\begin{equation}\label{eq:mu-test}
\begin{aligned}
&\varepsilon^2(D_t\nabla\theta_\phi^{n+1},
                         \nabla\theta_\phi^{n+1})
+\lambda(D_t\theta_\phi^{n+1},\theta_\phi^{n+1})
+\norm{\nabla\theta_\mu^{n+1}}^2\\
&\qquad=(R_2^{n+1},\theta_\mu^{n+1})
        -(Z_2^{n+1},D_t\theta_\phi^{n+1}).
\end{aligned}
\end{equation}

To estimate the first residual term, take \(w_h=1\) in \eqref{eq:bdf-weak2}. Since \(\theta_\phi^{n+1}\) has zero mean, \((\theta_\mu^{n+1},1)=(Z_2^{n+1},1)\). Poincaré--Wirtinger then gives
\[
\norm{\theta_\mu^{n+1}}
\le C_\Omega\norm{\nabla\theta_\mu^{n+1}}+\norm{Z_2^{n+1}},
\]
and hence
\[
\bigl|(R_2^{n+1},\theta_\mu^{n+1})\bigr|
\le \tfrac14\norm{\nabla\theta_\mu^{n+1}}^2
+C_\Omega\bigl(\norm{R_2^{n+1}}^2+\norm{Z_2^{n+1}}^2\bigr).
\]
For the second term, use \(D_t\theta_\phi^{n+1}\in V_h\) to replace \(Z_2^{n+1}\) by \(P_hZ_2^{n+1}\) in the inner product. With \(v_h=P_hZ_2^{n+1}\), equation \eqref{eq:bdf-weak1} gives
\[
(Z_2^{n+1},D_t\theta_\phi^{n+1})
=(R_2^{n+1},P_hZ_2^{n+1})
 -(\nabla\theta_\mu^{n+1},\nabla P_hZ_2^{n+1}).
\]
The stability of \(P_h\) in \(L^2\) and \(H^1\) now yields
\[
\bigl|(Z_2^{n+1},D_t\theta_\phi^{n+1})\bigr|
\le \tfrac14\norm{\nabla\theta_\mu^{n+1}}^2
 +C\bigl(\norm{R_2^{n+1}}^2+\norm{Z_2^{n+1}}_{H^1}^2\bigr).
\]
With both estimates, \eqref{eq:mu-test} reduces to
\begin{equation}\label{eq:h1-step}
\begin{aligned}
&\varepsilon^2(D_t\nabla\theta_\phi^{n+1}, \nabla\theta_\phi^{n+1})
+\lambda(D_t\theta_\phi^{n+1},\theta_\phi^{n+1})
+\tfrac12\norm{\nabla\theta_\mu^{n+1}}^2\\
&\qquad\le C\bigl(\norm{R_2^{n+1}}^2
                   +\norm{Z_2^{n+1}}_{H^1}^2\bigr).
\end{aligned}
\end{equation}

Theorem \ref{thm:l2err} bounds \(\lvert r_h^n\rvert\) for \(1\le n\le N\), and \(r_h^0=0\). The residual estimates \eqref{eq:R2} and \eqref{eq:Z2} therefore give
\[
\norm{R_2^{n+1}}^2+\norm{Z_2^{n+1}}_{H^1}^2
\le C_T\bigl(\norm{\nabla\theta_\phi^n}^2
             +\norm{\nabla\theta_\phi^{n-1}}^2
             +(h^k+\dt^2)^2\bigr).
\]
Multiply \eqref{eq:h1-step} by \(4\dt\), use \eqref{eq:bdf-identity} for both difference terms, and sum over \(1\le n\le m-1\). Because \(\theta_\phi^0=0\), the two sums of past gradient errors are bounded by twice \(\sum_{n=1}^{m-1}\norm{\nabla\theta_\phi^n}^2\). The startup contribution is
\[
5\varepsilon^2\norm{\nabla\theta_\phi^1}^2+5\lambda\norm{\theta_\phi^1}^2
\le C_T(h^k+\dt^2)^2
\]
by \eqref{eq:start-order}. Dropping the nonnegative squared second differences gives, for \(1\le m\le N\),
\begin{equation}\label{eq:h1-gronwall}
\begin{aligned}
&\varepsilon^2\bigl(
  \norm{\nabla\theta_\phi^m}^2
 +\norm{\nabla(2\theta_\phi^m-\theta_\phi^{m-1})}^2\bigr)\\
&\quad{}+\lambda\bigl(
  \norm{\theta_\phi^m}^2
 +\norm{2\theta_\phi^m-\theta_\phi^{m-1}}^2\bigr)
 +2\dt\sum_{n=1}^{m-1}\norm{\nabla\theta_\mu^{n+1}}^2\\
&\qquad\le C_T(h^k+\dt^2)^2
 +C_T\dt\sum_{n=1}^{m-1}\norm{\nabla\theta_\phi^n}^2.
\end{aligned}
\end{equation}
Discrete Gronwall controls the first term uniformly in \(m\). Returning to \eqref{eq:h1-gronwall} at \(m=N\), we conclude that
\[
\max_{0\le m\le N}\norm{\nabla\theta_\phi^m}^2
+\dt\sum_{n=1}^{N-1}\norm{\nabla\theta_\mu^{n+1}}^2
\le C_T(h^k+\dt^2)^2.
\]
Poincaré--Wirtinger for \(\theta_\phi^m\) and the Ritz estimate \eqref{eq:rho} give \eqref{eq:h1-order}. For \(\mu\), add the gradient projection error from \eqref{eq:rho-mu} to the second term above and use \eqref{eq:mu-l2-order} for the \(L^2\) part of the norm. This proves \eqref{eq:mu-order}.

For \eqref{eq:h1-sum}, take the gradient in the finite element identity
\[
-\varepsilon^2\Delta_h\theta_\phi^{n+1}
=\theta_\mu^{n+1}-\lambda\theta_\phi^{n+1}-P_hZ_2^{n+1}.
\]
By \(H^1\) stability of \(P_h\),
\[
\begin{aligned}
\dt\sum_{n=1}^{N-1}\norm{\nabla\Delta_h\theta_\phi^{n+1}}^2
&\le C_{\varepsilon,\lambda}\dt\sum_{n=1}^{N-1}
\bigl(\norm{\nabla\theta_\mu^{n+1}}^2
     +\norm{\nabla\theta_\phi^{n+1}}^2
     +\norm{Z_2^{n+1}}_{H^1}^2\bigr)\\
&\le C_T(h^k+\dt^2)^2 .
\end{aligned}
\]
Here the last inequality uses the gradient estimates above and the \(H^1\) bound on \(Z_2^{n+1}\). Combining it with \eqref{eq:l2-lap-sum} proves \eqref{eq:h1-sum}.
\end{proof}

\begin{corollary}[Error estimates for the
corrected phase-field variable and correction factor]
\label{cor:barerr}
Under the hypotheses of Theorem~\ref{thm:h1err}, the corrected phase-field variable and the correction factor satisfy
\begin{align}
\max_{1\le n\le N}\norm{\bar\phi_h^n-\phi(t_n)}
&\le C_T(h^{k+1}+\dt^2),\label{eq:bar-l2}\\
\max_{1\le n\le N}\norm{\bar\phi_h^n-\phi(t_n)}_{H^1}
&\le C_T(h^k+\dt^2),\label{eq:bar-h1}\\
\max_{1\le n\le N}|1-\xi_h^n|
&\le C_T(h^{k+1}+\dt^2).\label{eq:xi}
\end{align}
The error in the mass of the corrected phase-field variable satisfies
\begin{equation}\label{eq:corrected-mass-error}
\max_{0\le n\le N}
\left|\int_\Omega(\bar\phi_h^n-\phi_0)\,\dd x\right|
\le C_T\left|\int_\Omega\phi_0\,\dd x\right|
       (h^{k+1}+\dt^2).
\end{equation}
\end{corollary}

\begin{proof}
The auxiliary-variable estimate \eqref{eq:l2-order} gives \eqref{eq:xi} since \(|1-\xi_h^n|=|r_h^n|/\Etil_h^n\) and \(\Etil_h^n\ge C_0\) for \(1\le n\le N\). For \(s=0,1\), the relation \(\bar\phi_h^n=\xi_h^n\phi_h^n\) gives
\[
\norm{\bar\phi_h^n-\phi^n}_{H^s}
\le \norm{\phi_h^n-\phi^n}_{H^s}
    + |1-\xi_h^n|\,\norm{\phi_h^n}_{H^s}.
\]
By \eqref{eq:phiH1}, the correction contributes at most \(C_T(h^{k+1}+\dt^2)\) in either norm. The estimates for the uncorrected phase-field variable, \eqref{eq:l2-order} and \eqref{eq:h1-order},
give \eqref{eq:bar-l2} and \eqref{eq:bar-h1}.

Finally, Theorem \ref{thm:mass} gives \(\int_\Omega \phi_h^n\,\dd x=\int_\Omega \phi_0\,\dd x\). Since \(\bar\phi_h^n=\xi_h^n\phi_h^n\), it follows that
\[
\int_\Omega(\bar\phi_h^n-\phi_0)\,\dd x
=(\xi_h^n-1)\int_\Omega\phi_0\,\dd x,
\qquad 0\le n\le N.
\]
The mass error vanishes at \(n=0\) because \(\xi_h^0=1\). Taking absolute values and applying \eqref{eq:xi} for
\(1\le n\le N\) therefore yields \eqref{eq:corrected-mass-error}. In particular, if \(\int_\Omega\phi_0\,\dd x=0\), then \(\int_\Omega\bar\phi_h^n\,\dd x=0\) at every time level.
\end{proof}

\begin{remark}[Approximation of the relaxed energy]
By the definition of the relaxed energy,
\(\Ehat_h^n-C_0=E_h^n+r_h^n\).
The triangle inequality therefore gives
\[
\begin{aligned}
\left|\Ehat_h^n-C_0-E(\phi(t_{n+1/2}))\right|
&\le \left|E_h^n-E(\phi(t_{n+1/2}))\right|
+|r_h^n|\\
&\le C_T(h^{k+1}+\dt^2),
\qquad 1\le n\le N,
\end{aligned}
\]
where the second inequality follows from
Lemma~\ref{lem:hist} and the estimates for
\(M_N\) and \(r_h^n\) in Theorem~\ref{thm:l2err}
and its proof.
Thus, after subtracting \(C_0\), the relaxed energy
approximates the continuous free energy at
\(t_{n+1/2}\) with the same convergence order as
the discrete energy \(E_h^n\).
\end{remark}

\section{Numerical experiments}
\label{Section5}
In this section, we first use a manufactured solution
to verify the temporal and spatial convergence rates
of the BDF2--RAV finite element scheme. We then compare BDF2--RAV and BDF2--SAV on problems with periodic and homogeneous Neumann boundary conditions, focusing on long-time accuracy and CPU time. Finally, we simulate phase separation and coarsening in a 3-D solid torus.

\subsection{Convergence test}
We examine the temporal and spatial accuracy of the BDF2--RAV scheme on $\Omega=(-\pi/2,\pi/2)^2$ up to $T=1$. We set $\varepsilon^2=0.5$, $\lambda=0$, and $C_0=1$. An external forcing term is introduced so that
the equation admits the exact solution
\[
\phi(x,y,t)=\cos t\sin x\sin y.
\]
Homogeneous Neumann boundary conditions are imposed on both $\phi$ and $\mu$. We divide each side of $\Omega$ into $M$ equal intervals and let $h=\pi/M$ denote the side length of each resulting square. We use continuous
piecewise quadratic elements for both the phase-field variable and the chemical potential variable. 

\begin{figure}[!htbp]
\centering
\begin{minipage}[t]{.486\linewidth}
  \centering\includegraphics[width=\linewidth]{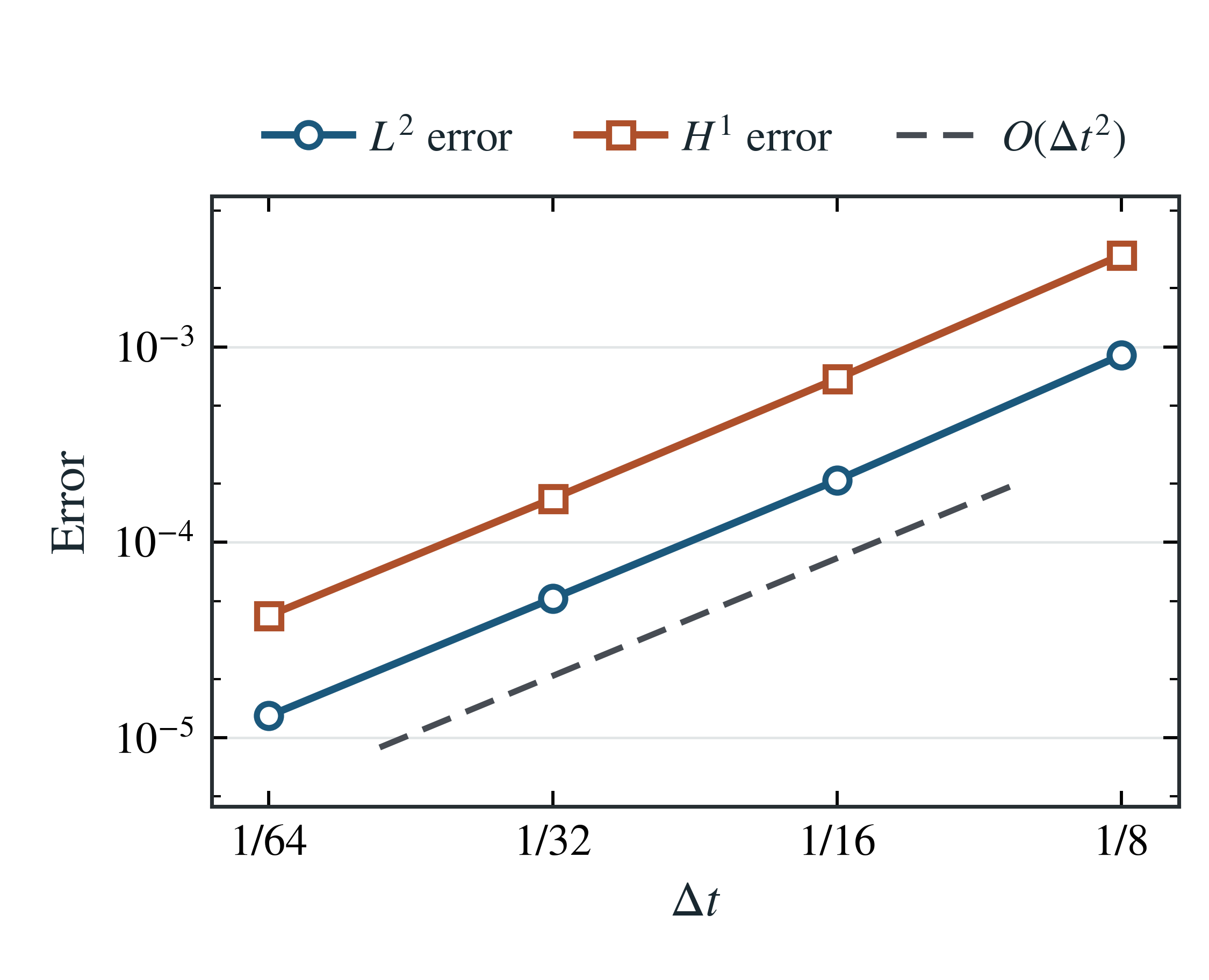}\\[-1pt]
  {\footnotesize (a) Temporal convergence}
\end{minipage}\hfill
\begin{minipage}[t]{.486\linewidth}
  \centering\includegraphics[width=\linewidth]{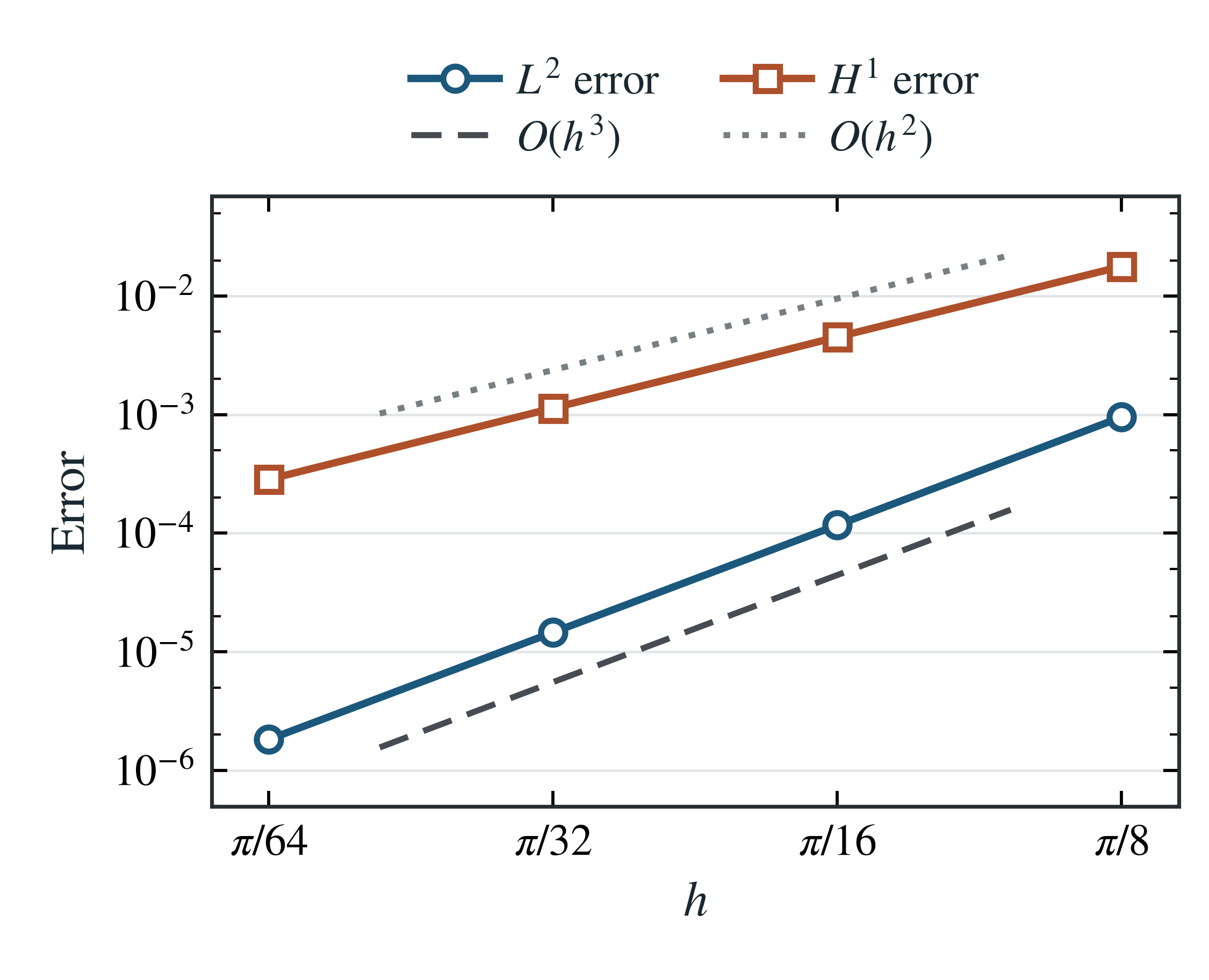}\\[-1pt]
  {\footnotesize (b) Spatial convergence}
\end{minipage}
	
\caption{$L^2$ and $H^1$ errors of the phase-field variable at $T=1$ for the BDF2--RAV scheme with $P_2$ finite elements. The mesh width is fixed at $h=\pi/256$ in (a), and the time step is fixed at $\Delta t=1/512$ in (b).}
    \label{figure1}
\end{figure}

For the temporal convergence test, we fix $h=\pi/256$ and take $\Delta t=1/8,\allowbreak\,1/16,\allowbreak\,1/32,\allowbreak\,1/64$. For the spatial convergence, we fix $\Delta t=1/512$ and successively double $M$ from $8$ to $64$. Numerical results at $T=1$ are presented in Figure \ref{figure1}. The phase-field approximation exhibits second-order convergence in time in both the $L^2$ and $H^1$ norms. With $P_2$ elements, the observed spatial convergence rates are approximately three in $L^2$ and two in $H^1$. These rates are consistent with the error estimates in Theorems \ref{thm:l2err} and \ref{thm:h1err}.

\FloatBarrier
\subsection{Comparison with the BDF2--SAV scheme}
We compare the accuracy and computational cost of the proposed BDF2--RAV scheme with those of the BDF2--SAV scheme \cite{SXY2018}. We extend the manufactured solution $\phi(x,y,t)=\cos(t)\sin x\sin y$ of Subsection 5.1 to $T=64$, so that the simulation covers ten complete periods. We use the same model parameters as in the convergence test and run both schemes on a fixed mesh with $h=\pi/256$ for $\Delta t=1/4,\,1/8$, and $1/16$.

For $\lambda=0$, the SAV formulation introduces
the functional
\[
q(v)=\left(\int_\Omega F(v)\,\dd x+C_0\right)^{1/2},
\]
and the scalar auxiliary variable $q(t)=q(\phi(t))$. Let $z_h^{n+1}=2\phi_h^n-\phi_h^{n-1}$ and
$b_h^{n+1}=F'(z_h^{n+1})/q(z_h^{n+1})$. For $n\geq1$, the
BDF2--SAV scheme seeks $(\phi_h^{n+1},\mu_h^{n+1},q_h^{n+1}) \in V_h\times V_h\times\mathbb{R}$ such that, for all $v_h,w_h\in V_h$,
\begin{equation}\label{eq:comparison-bdf2-sav}
\begin{aligned}
 (D_t\phi_h^{n+1},v_h)+(\nabla\mu_h^{n+1},\nabla v_h)
    &=(g^{n+1},v_h),\\
 (\mu_h^{n+1},w_h)
    &=\varepsilon^2(\nabla\phi_h^{n+1},\nabla w_h)
      +q_h^{n+1}(b_h^{n+1},w_h),\\
 D_t q_h^{n+1}
    &=\tfrac12(b_h^{n+1},D_t\phi_h^{n+1}).
\end{aligned}
\end{equation}
Here $g^{n+1}=g(\cdot,t_{n+1})$. Both schemes start from the same Ritz projection $\phi_h^0=R_h\phi_0$. For the SAV scheme, we set $q_h^0=q(\phi_h^0)$ and take one backward Euler step with $b_h^1=F'(\phi_h^0)/q(\phi_h^0)$. For the RAV scheme, we include the discrete work $\Delta t\,(g^{n+1},\mu_h^{n+1})$ in the discrete energy balance used to update $r_h^{n+1}$.

\begin{figure}[!htbp]
	\centering
	\includegraphics[width=.88\linewidth]{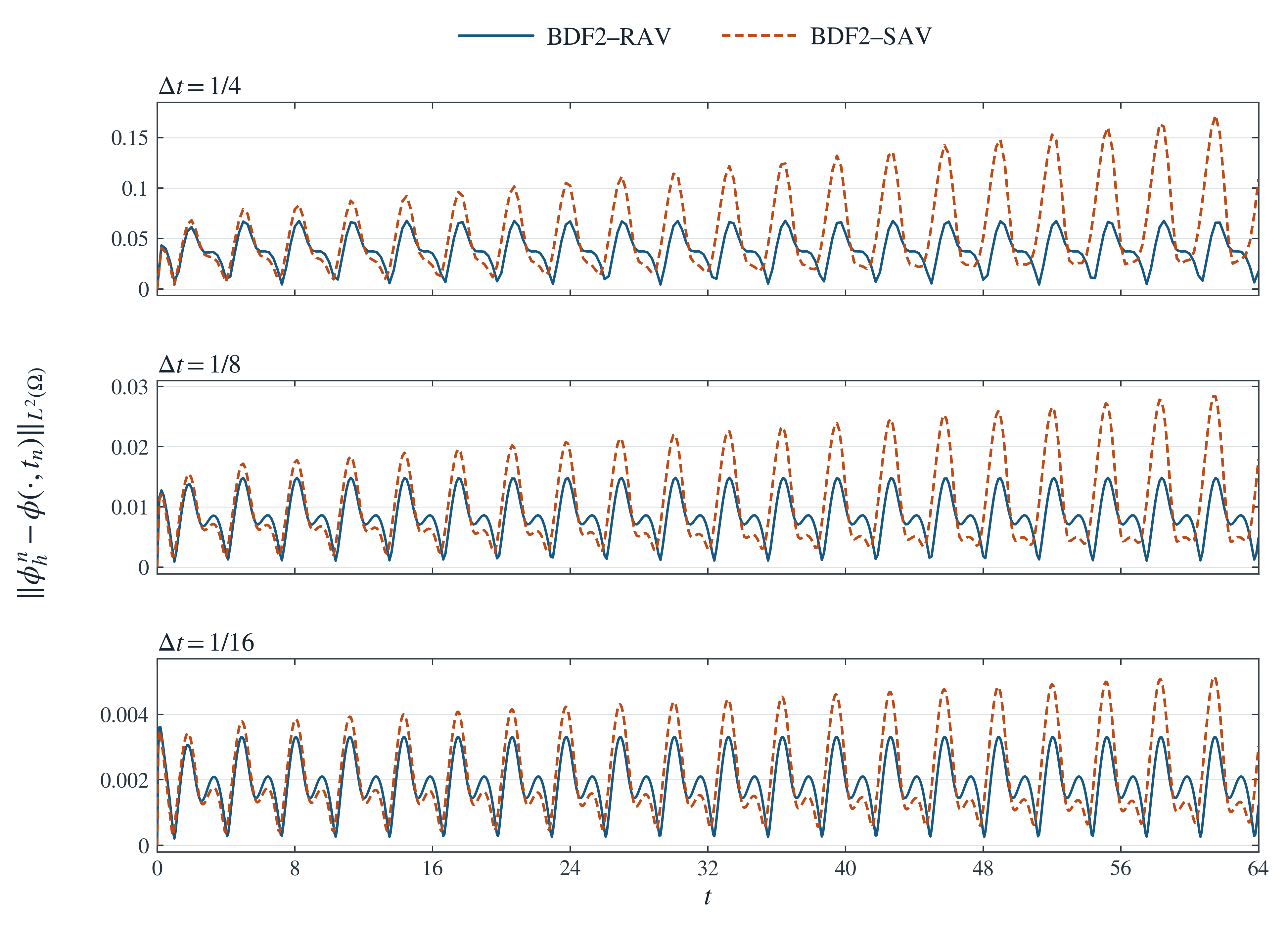}
	\caption{$L^2$ error in the phase-field variable for BDF2--RAV and BDF2--SAV schemes on $0\leq t\leq 64$.}
	\label{figure2}
\end{figure}

Figure \ref{figure2} shows the evolution of the $L^2$ error in the phase-field variable. The two schemes have comparable errors during the first few oscillations. For each fixed time-step size, the error peaks of BDF2--RAV
remain approximately constant over time, whereas those of BDF2--SAV increase progressively. The difference is most pronounced at $\Delta t=1/4$, where the maximum error over the tenth complete period is approximately $6.75\times10^{-2}$ for BDF2--RAV and $1.72\times10^{-1}$ for BDF2--SAV, a reduction of about $61\%$. Time-step refinement significantly reduces the errors of both schemes. However, the error peaks of BDF2--RAV remain at a relatively low level, and those of BDF2--SAV continue to increase over time.

\begin{figure}[!htbp]
	\centering
	\includegraphics[width=.94\linewidth]{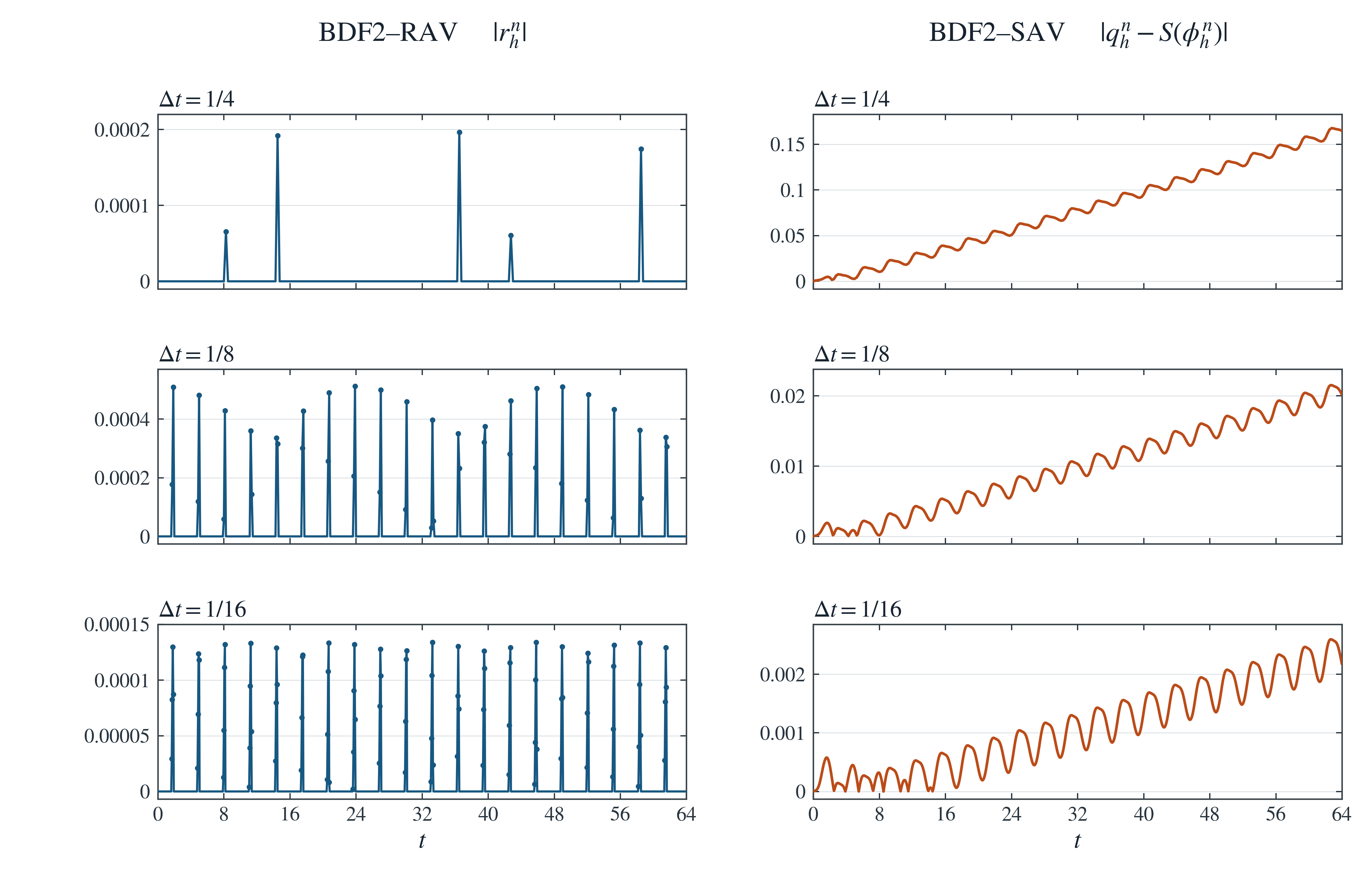}
	\caption{The errors between the auxiliary and original variables for the BDF2--RAV and BDF2--SAV schemes.}
	\label{figure3}
\end{figure}

Figure \ref{figure3} compares each auxiliary variable with its defining value. For the BDF2--RAV scheme, $|r_h^n|$ is zero at most time levels and takes small nonzero values only over brief intervals. For the BDF2--SAV scheme, the discrepancy $|q_h^n-q(\phi_h^n)|$ fluctuates within each period but accumulates over time at all three step sizes. This accumulation is most pronounced at $\Delta t=1/4$, where the maximum discrepancy increases from $0.0154$ in the first period to $0.168$ in the tenth. Since $q_h^n$ scales the nonlinear term in the discrete chemical potential variable, its departure from $q(\phi_h^n)$ affects subsequent phase-field updates. The accumulation of this discrepancy contributes to the progressively higher peaks in the BDF2--SAV phase-field error shown in Figure \ref{figure2}.

\begin{figure}[!htbp]
	\centering
	\includegraphics[width=.84\linewidth]{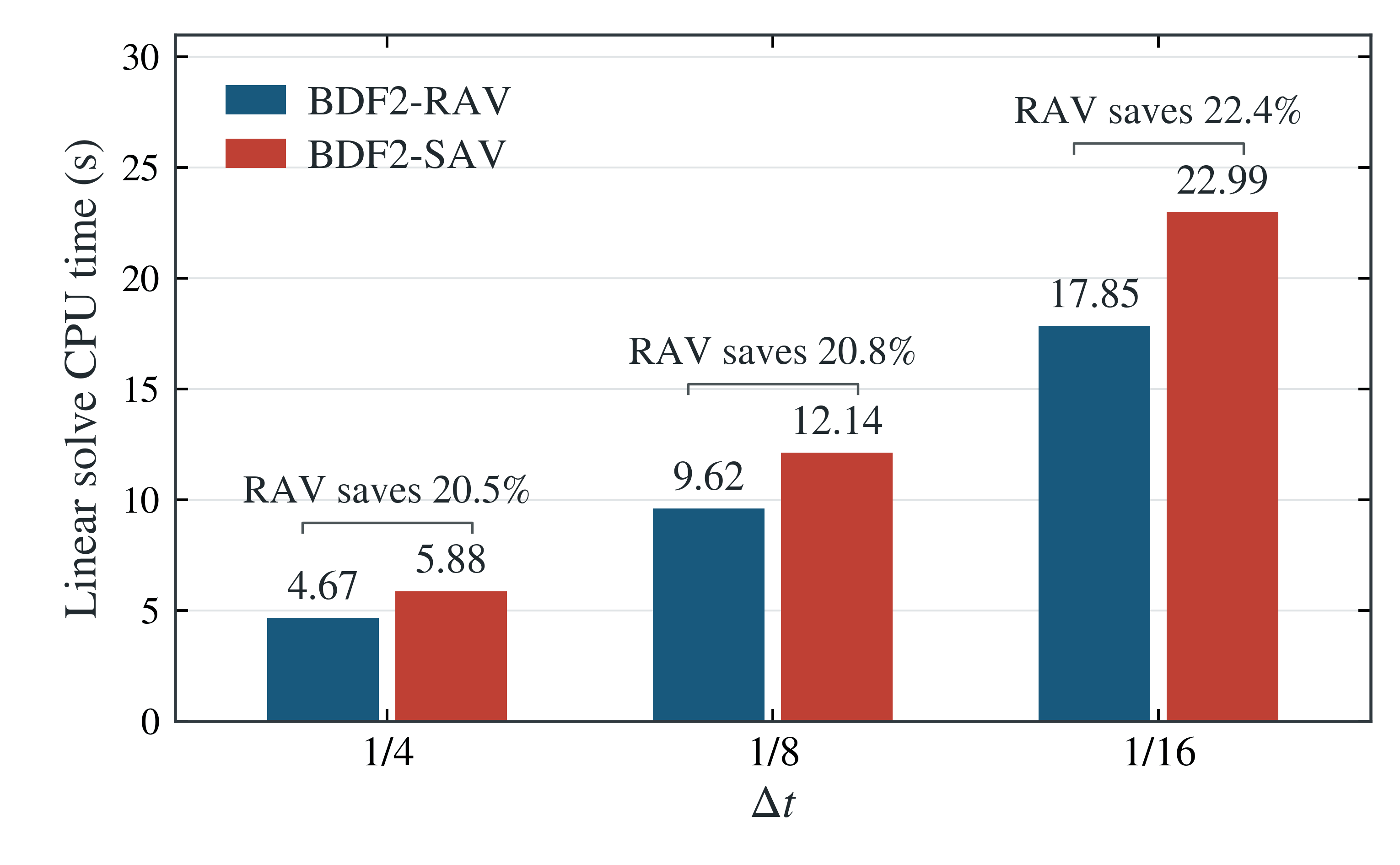}
	\caption{Comparison of the CPU times for linear solves in the BDF2--RAV and BDF2--SAV schemes at different time-step sizes.}
	\label{figure4}
\end{figure}

It can be seen from Figure~\ref{figure4} that BDF2--RAV reduces the CPU time spent on linear solves by approximately $20\%$ relative to BDF2--SAV. Since the final time is fixed, halving $\Delta t$ doubles the number
of time steps over which the per-step savings accumulate.

We further examine the accuracy of the BDF2--RAV and BDF2--SAV schemes for unforced phase separation under periodic boundary conditions on $\Omega=(0,2)^2$. We take $\varepsilon=0.05$, $\lambda=1$, and $C_0=4$, with a constant mobility of $0.1$ in the phase equation. All computations use continuous $P_2$ elements on a uniform mesh with $h=1/32$ and start from the same initial phase-field variable $\phi_h^0=0.4\,\mathrm{Rand}(x,y)$, where the nodal values of $\mathrm{Rand}$ are sampled independently and uniformly from $[-1,1]$.  For the reference solution, we fix $\xi_h^n=1$ and apply the resulting BDF2--IMEX scheme on the same mesh with $\Delta t_{\mathrm{ref}}=10^{-4}$.

\begin{figure}[!htbp]
	\centering
	\includegraphics[width=\linewidth]{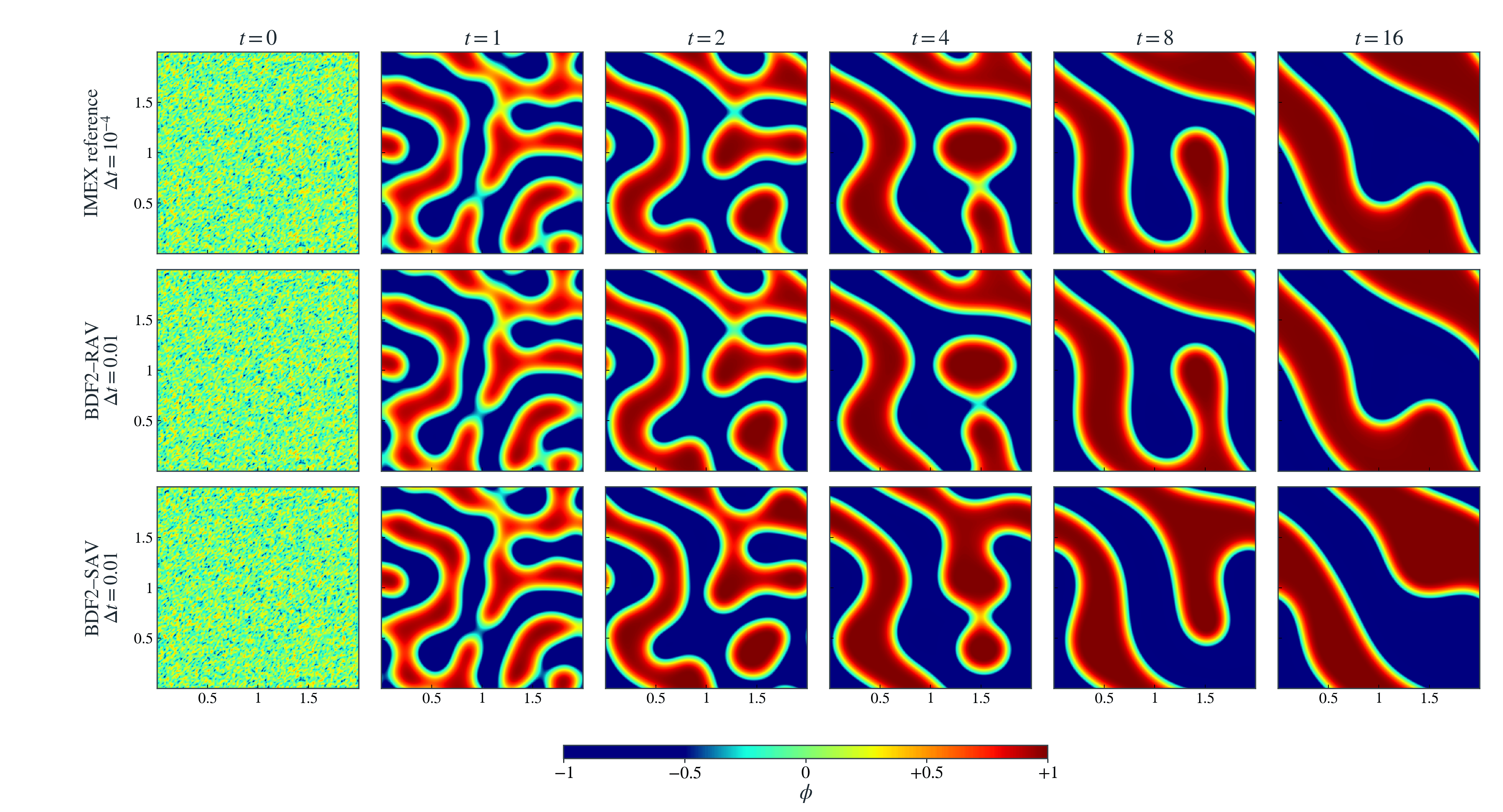}
	\caption{Comparison of the BDF2--RAV and BDF2--SAV phase-field variables with the IMEX reference solution during phase separation and coarsening on a periodic domain.}
	\label{figure5}
\end{figure}

\begin{figure}[!htbp]
	\centering
	\includegraphics[width=\linewidth]{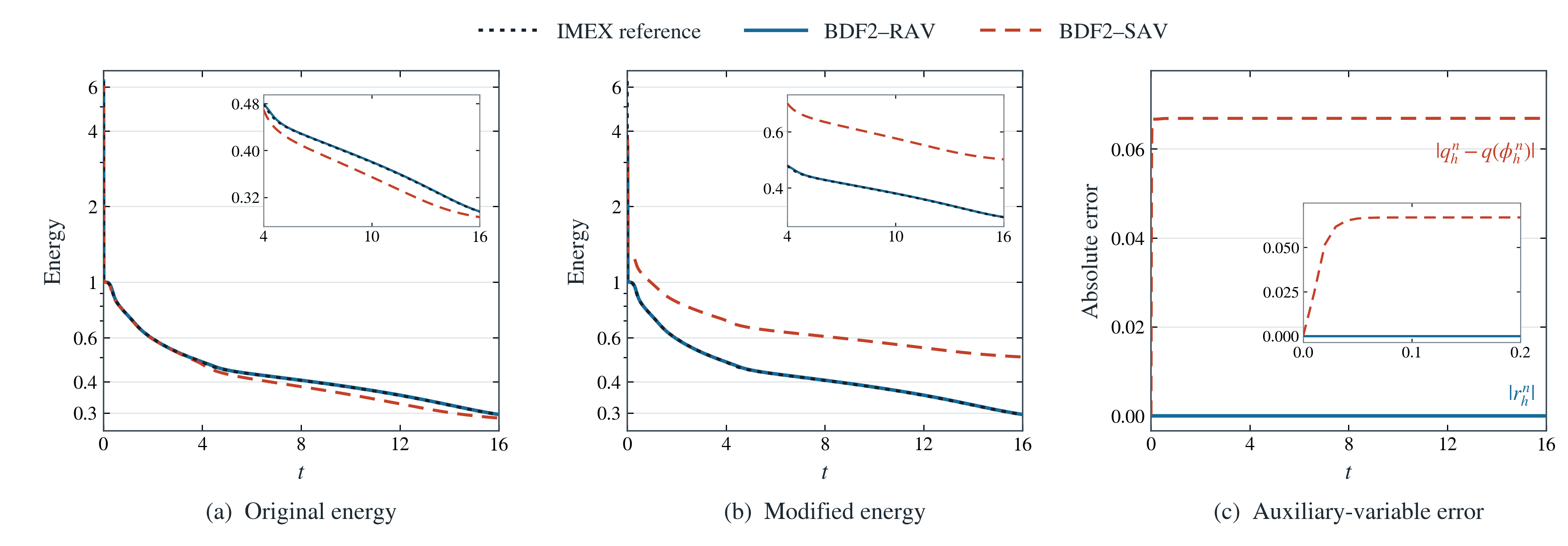}
	\caption{Original energy, modified energy, and auxiliary-variable errors for the phase separation test.}
	\label{figure6}
\end{figure}

Figure \ref{figure5} shows that both schemes capture the initial separation into regions with $\phi\approx\pm1$. The difference in interface position becomes pronounced during coarsening. At $t=8$, the reference solution exhibits a finger-like protrusion of the positive phase extending upward from the lower edge in the right half of the periodic cell. BDF2--RAV closely reproduces this feature, whereas BDF2--SAV predicts a downward protrusion from the upper edge in the same region. At $t=16$, the relative $L^2(\Omega)$ error of BDF2--SAV with respect to the IMEX reference solution exceeds $100\%$, while that of BDF2--RAV is approximately $1.5\%$. Figure \ref{figure6} (a, b) compares the original and modified energies with the original energy of the IMEX solution. During coarsening, both BDF2--RAV energy curves closely follow the reference curve. For BDF2--SAV, the original energy falls slightly below the reference curve, and the modified energy remains substantially above it. Panel (c) shows that $r_h^n=0$ at every time level, so the RAV correction remains inactive throughout this test. The BDF2--SAV scheme updates the auxiliary variable by discretizing
the time derivative of the algebraic constraint $q=q(\phi)$. Thus, local errors in the auxiliary variable update may accumulate over time. In this test, the discrepancy $|q_h^n-q(\phi_h^n)|$ builds up primarily during the initial transient and persists throughout coarsening, contributing to the pronounced gap between the original and modified SAV energies.

\FloatBarrier
\subsection{Phase separation and coarsening in a torus}
In the final experiment, we consider phase separation and coarsening in a solid torus. This geometry has also been used in finite element simulations of the Cahn--Hilliard--Cook equation \cite{khodadadian2019multilevel}. Here we solve the unforced Cahn--Hilliard equation in the domain
\[
  \Omega=\bigl\{(x,y,z)\in\mathbb{R}^3:
  \bigl(\sqrt{x^2+y^2}-R\bigr)^2+z^2<r^2\bigr\},
  \qquad R=0.84,\quad r=0.42.
\]
We set $\varepsilon=0.05$ and $C_0=1$. Homogeneous Neumann boundary conditions are imposed on $\phi$ and $\mu$. Both variables are approximated by continuous piecewise linear finite elements on a tetrahedral mesh. The initial phase-field variable $\phi_h^0$ is generated from independent uniform nodal samples on $[-1,1]$ and shifted to have zero spatial mean. The solution is advanced to $T=2.4$ with a time step of $\Delta t=1.5\times10^{-3}$.

\begin{figure}[!htbp]
	\centering
	\includegraphics[width=\linewidth]{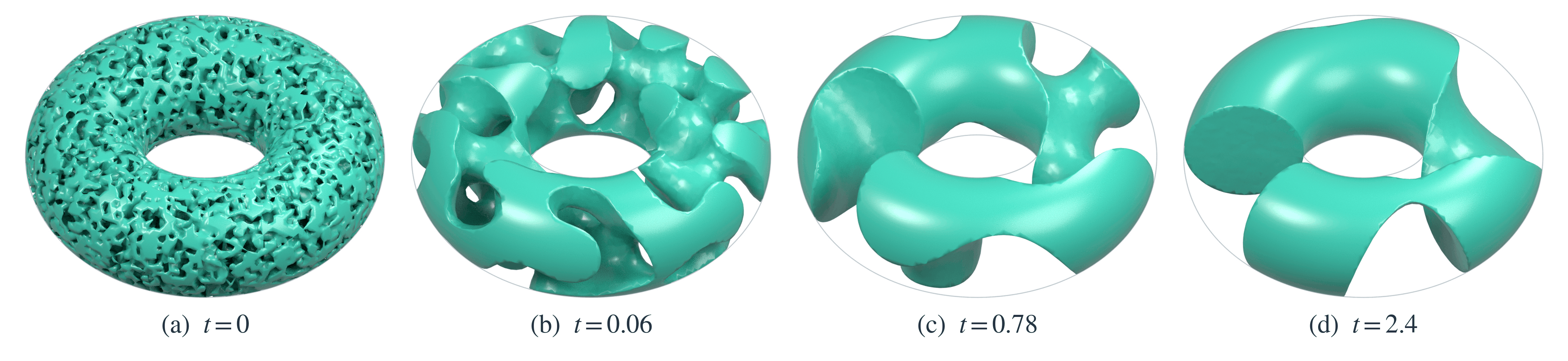}
	\caption{Evolution of the positive phase $\{\phi_h^n>0\}$ in the solid torus.}
	\label{figure7}
\end{figure}

\begin{figure}[!htbp]
	\centering
	\includegraphics[width=\linewidth]{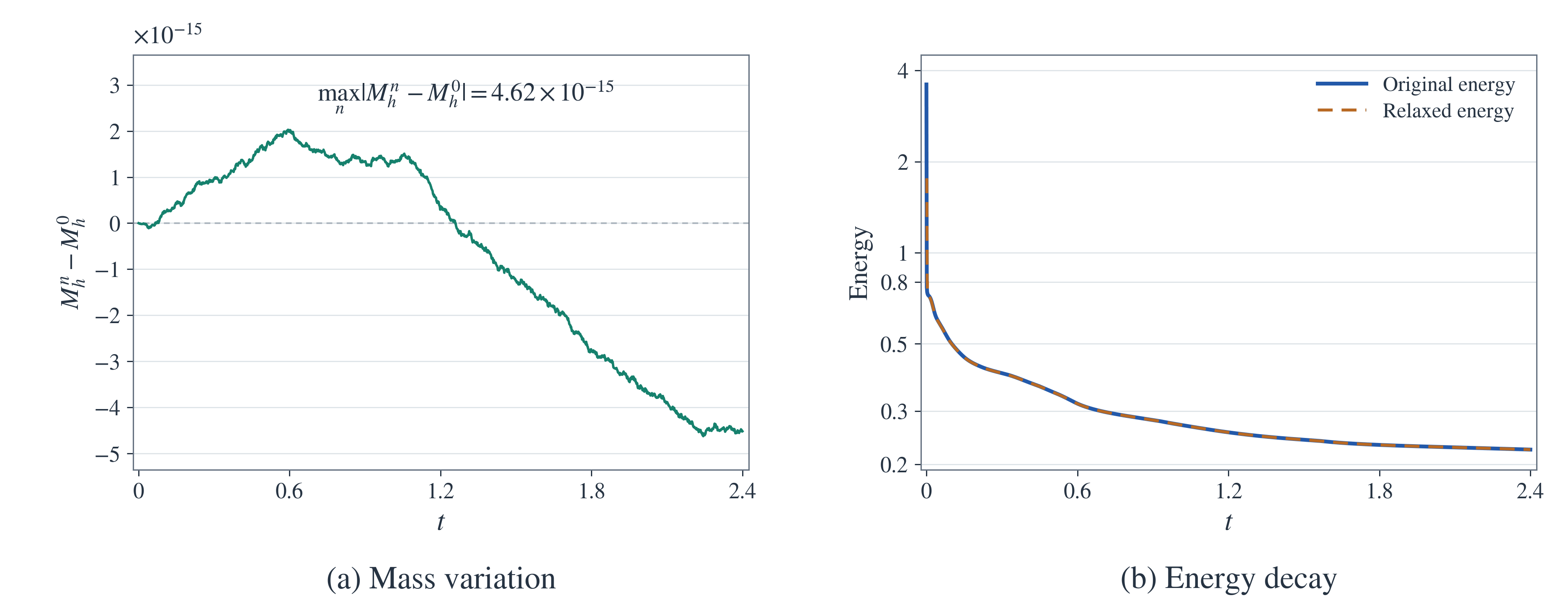}
	\caption{Mass variation and energy decay during coarsening in the solid torus.}
	\label{figure8}
\end{figure}

Figure \ref{figure7} shows the phase morphology at four representative times. The initially disordered mixture develops an interconnected pattern. As coarsening proceeds, narrow strands disappear and broader regions remain, reducing the area of the interface between the two phases. In this simulation, the discrete mass is conserved to machine precision, as indicated in Figure \ref{figure8}(a). It can be observed from Figure \ref{figure8}(b) that the original energy decreases rapidly at first and more gradually during coarsening. Since $r_h^n=0$ throughout the simulation, the RAV correction remains inactive and $\widehat E_h^n-C_0=E_h^n$.

\FloatBarrier
\section{Conclusions and remarks}
\label{Section6}
We have established optimal error estimates for the BDF2--RAV mixed finite element approximation of the Cahn--Hilliard equation. Each BDF2 step requires one linear solve with a fixed coefficient matrix, followed by an explicit scalar update. The scheme unconditionally conserves the mass of the primary phase-field variable and satisfies a discrete dissipation law for the relaxed energy. Compared with the BDF2--SAV scheme, the proposed BDF2--RAV scheme achieves smaller phase-field errors in the long-time simulations.

In future work, we will extend the RAV finite element framework to other dissipative systems and establish optimal error estimates for the resulting fully discrete schemes. Systems of interest include the incompressible Navier--Stokes equations \cite{li2021new}, the Cahn--Hilliard--Navier--Stokes system \cite{diegel2017convergence}, and phase-field models arising in biomedical applications \cite{wang2025stability,shen2022energy}.

\section*{Acknowledgments}
N. Li was partially supported by the Shandong Provincial Natural Science Foundation (Grant No. ZR2023QA018). P. Lin was partially supported by the National Natural Science Foundation of China (Grant No. 12371388) and the Beijing Natural Science Foundation (Grant No. IS25005). Z. Wang was partially supported by the National Natural Science Foundation of China (Grant No. 12501535) and the Scientific Research Fund of Beijing Normal University (Grant No. 12900-312200502405).

\bibliographystyle{siamplain}
\bibliography{Ref}

@article{CH1958,
  author  = {Cahn, John W. and Hilliard, John E.},
  title   = {Free energy of a nonuniform system. {I}. {Interfacial} free energy},
  journal = {J. Chem. Phys.},
  year    = {1958},
  volume  = {28},
  number  = {2},
  pages   = {258--267},
  doi     = {10.1063/1.1744102}
}

@article{Cahn1961,
  author  = {Cahn, John W.},
  title   = {On spinodal decomposition},
  journal = {Acta Metall.},
  year    = {1961},
  volume  = {9},
  number  = {9},
  pages   = {795--801},
  doi     = {10.1016/0001-6160(61)90182-1}
}

@article{EFM1989,
  author  = {Elliott, Charles M. and French, Donald A. and Milner, Fabio A.},
  title   = {A second order splitting method for the {Cahn--Hilliard} equation},
  journal = {Numer. Math.},
  year    = {1989},
  volume  = {54},
  number  = {5},
  pages   = {575--590},
  doi     = {10.1007/BF01396363}
}

@article{EL1992,
  author  = {Elliott, Charles M. and Larsson, Stig},
  title   = {Error estimates with smooth and nonsmooth data for a finite element
             method for the {Cahn--Hilliard} equation},
  journal = {Math. Comp.},
  year    = {1992},
  volume  = {58},
  number  = {198},
  pages   = {603--630, S33--S36},
  doi     = {10.1090/S0025-5718-1992-1122067-1}
}

@article{FP2004,
  author  = {Feng, Xiaobing and Prohl, Andreas},
  title   = {Error analysis of a mixed finite element method for the
             {Cahn--Hilliard} equation},
  journal = {Numer. Math.},
  year    = {2004},
  volume  = {99},
  number  = {1},
  pages   = {47--84},
  doi     = {10.1007/s00211-004-0546-5}
}

@article{DWW2016,
  author  = {Diegel, Amanda E. and Wang, Cheng and Wise, Steven M.},
  title   = {Stability and convergence of a second-order mixed finite element
             method for the {Cahn--Hilliard} equation},
  journal = {IMA J. Numer. Anal.},
  year    = {2016},
  volume  = {36},
  number  = {4},
  pages   = {1867--1897},
  doi     = {10.1093/imanum/drv065}
}

@article{Eyre1998,
  author  = {Eyre, David J.},
  title   = {Unconditionally gradient stable time marching the
             {Cahn--Hilliard} equation},
  journal = {Mater. Res. Soc. Sympos. Proc.},
  year    = {1998},
  volume  = {529},
  pages   = {39--46},
  doi     = {10.1557/PROC-529-39}
}

@article{WY2018,
  author  = {Wang, Lin and Yu, Haijun},
  title   = {On efficient second order stabilized semi-implicit schemes for
             the {Cahn--Hilliard} phase-field equation},
  journal = {J. Sci. Comput.},
  year    = {2018},
  volume  = {77},
  number  = {2},
  pages   = {1185--1209},
  doi     = {10.1007/s10915-018-0746-2}
}

@article{SXY2018,
  author  = {Shen, Jie and Xu, Jie and Yang, Jiang},
  title   = {The scalar auxiliary variable ({SAV}) approach for gradient flows},
  journal = {J. Comput. Phys.},
  year    = {2018},
  volume  = {353},
  pages   = {407--416},
  doi     = {10.1016/j.jcp.2017.10.021}
}

@article{SX2018,
  author  = {Shen, Jie and Xu, Jie},
  title   = {Convergence and error analysis for the scalar auxiliary variable
             ({SAV}) schemes to gradient flows},
  journal = {SIAM J. Numer. Anal.},
  year    = {2018},
  volume  = {56},
  number  = {5},
  pages   = {2895--2912},
  doi     = {10.1137/17M1159968}
}

@article{SXY2019,
  author  = {Shen, Jie and Xu, Jie and Yang, Jiang},
  title   = {A new class of efficient and robust energy stable schemes for
             gradient flows},
  journal = {SIAM Rev.},
  year    = {2019},
  volume  = {61},
  number  = {3},
  pages   = {474--506},
  doi     = {10.1137/17M1150153}
}

@article{CMS2020,
  author  = {Chen, Hongtao and Mao, Jingjing and Shen, Jie},
  title   = {Optimal error estimates for the scalar auxiliary variable
             finite-element schemes for gradient flows},
  journal = {Numer. Math.},
  year    = {2020},
  volume  = {145},
  number  = {1},
  pages   = {167--196},
  doi     = {10.1007/s00211-020-01112-4}
}

@article{HS2022,
  author  = {Huang, Fukeng and Shen, Jie},
  title   = {A new class of implicit--explicit {{BDF}$k$} {SAV} schemes for
             general dissipative systems and their error analysis},
  journal = {Comput. Methods Appl. Mech. Engrg.},
  year    = {2022},
  volume  = {392},
  pages   = {Paper No. 114718},
  doi     = {10.1016/j.cma.2022.114718}
}

@article{JZZ2022,
  author  = {Jiang, Maosheng and Zhang, Zengyan and Zhao, Jia},
  title   = {Improving the accuracy and consistency of the scalar auxiliary
             variable ({SAV}) method with relaxation},
  journal = {J. Comput. Phys.},
  year    = {2022},
  volume  = {456},
  pages   = {Paper No. 110954},
  doi     = {10.1016/j.jcp.2022.110954}
}

@article{CWZ2025,
  author  = {Chen, Rui and Wang, Tingfeng and Zhao, Xiaofei},
  title   = {Improved scalar auxiliary variable schemes for original energy
             stability of gradient flows},
  journal = {J. Sci. Comput.},
  year    = {2025},
  volume  = {103},
  number  = {1},
  pages   = {Paper No. 16},
  doi     = {10.1007/s10915-025-02796-2}
}

@misc{WL2026,
  author        = {Wang, Zhaoyang and Lin, Ping},
  title         = {A regularized auxiliary variable ({RAV}) approach for gradient flows},
  year          = {2026},
  eprint        = {2604.03597},
  archivePrefix = {arXiv},
  primaryClass  = {math.NA},
  note          = {\href{https://arxiv.org/abs/2604.03597}{\mbox{arXiv:2604.03597}} [math.NA]}
}

@book{BS2008,
  author    = {Brenner, Susanne C. and Scott, L. Ridgway},
  title     = {The mathematical theory of finite element methods},
  edition   = {3rd},
  series    = {Texts in Applied Mathematics},
  volume    = {15},
  publisher = {Springer},
  address   = {New York},
  year      = {2008},
  doi       = {10.1007/978-0-387-75934-0}
}

@article{CT1987,
  author  = {Crouzeix, Michel and Thom{\'e}e, Vidar},
  title   = {The stability in {$L_p$} and {$W_p^1$} of the {$L_2$}-projection
             onto finite element function spaces},
  journal = {Math. Comp.},
  year    = {1987},
  volume  = {48},
  number  = {178},
  pages   = {521--532},
  doi     = {10.1090/S0025-5718-1987-0878688-2}
}

@article{FHL2007,
  author  = {Feng, Xiaobing and He, Yinnian and Liu, Chun},
  title   = {Analysis of finite element approximations of a phase field model
             for two-phase fluids},
  journal = {Math. Comp.},
  year    = {2007},
  volume  = {76},
  number  = {258},
  pages   = {539--571},
  doi     = {10.1090/S0025-5718-06-01915-6}
}

@article{lin1997sequential,
  author  = {Lin, Ping},
  title   = {A sequential regularization method for time-dependent
             incompressible {Navier--Stokes} equations},
  journal = {SIAM J. Numer. Anal.},
  year    = {1997},
  volume  = {34},
  number  = {3},
  pages   = {1051--1071},
  doi     = {10.1137/S0036142994270521}
}

@article{yan2018second,
  title={A second-order energy stable {BDF} numerical scheme for the {Cahn-Hilliard} equation},
  author={Yan, Yue and Chen, Wenbin and Wang, Cheng and Wise, Steven M},
  journal={Commun. Comput. Phys.},
  volume={23},
  number={2},
  pages={572--602},
  year={2018}
}

@article{khodadadian2019multilevel,
  title={A multilevel {Monte Carlo} finite element method for the stochastic {Cahn--Hilliard--Cook} equation},
  author={Khodadadian, Amirreza and Parvizi, Maryam and Abbaszadeh, Mostafa and Dehghan, Mehdi and Heitzinger, Clemens},
  journal={Computational mechanics},
  volume={64},
  number={4},
  pages={937--949},
  year={2019},
  publisher={Springer}
}

@article{li2021new,
  title={{New SAV-pressure correction methods for the Navier-Stokes equations: stability and error analysis}},
  author={Li, Xiaoli and Shen, Jie and Liu, Zhengguang},
  journal={Mathematics of Computation},
  volume={91},
  number={333},
  pages={141--167},
  year={2022}
}

@article{diegel2017convergence,
  title={Convergence analysis and error estimates for a second order accurate finite element method for the {Cahn–Hilliard–Navier–Stokes} system},
  author={Diegel, Amanda E. and Wang, Cheng and Wang, Xiaoming and Wise, Steven M.},
  journal={Numerische Mathematik},
  volume={137},
  number={3},
  pages={495--534},
  year={2017}
}

@article{zhang2026original,
  title={Original energy dissipation analysis of the regularized auxiliary variable ({RAV}) method for gradient flows and unconstrained optimization},
  author={Zhang, Xi and Xie, Jiyang and Wang, Zhaoyang},
  journal={Mathematics and Computers in Simulation},
  year={2026},
}

@article{wang2025stability,
  title={Stability and error analysis of structure-preserving schemes for a diffuse-interface tumor growth model},
  author={Wang, Zhaoyang and Lin, Ping and Yang, Junxiang},
  journal={SIAM Journal on Scientific Computing},
  volume={47},
  number={1},
  pages={B59--B86},
  year={2025},
  publisher={SIAM}
}

@article{shen2022energy,
  title={An Energy Stable {$C^0$} Finite Element Scheme for A Phase-Field Model of Vesicle Motion and Deformation},
  author={Shen, Lingyue and Xu, Zhiliang and Lin, Ping and Huang, Huaxiong and Xu, Shixin},
  journal={SIAM Journal on Scientific Computing},
  volume={44},
  number={1},
  pages={B122--B145},
  year={2022},
  publisher={SIAM}
}

@article{CLS2020,
  author  = {Cheng, Qing and Liu, Chun and Shen, Jie},
  title   = {A new {Lagrange} multiplier approach for gradient flows},
  journal = {Comput. Methods Appl. Mech. Engrg.},
  year    = {2020},
  volume  = {367},
  pages   = {Paper No. 113070},
  doi     = {10.1016/j.cma.2020.113070}
}

@article{Thomee2007,
  author  = {Thom{\'e}e, Vidar},
  title   = {Maximum-norm stability, smoothing and resolvent estimates
             for parabolic finite element equations},
  journal = {ESAIM Proc.},
  year    = {2007},
  volume  = {21},
  pages   = {98--107},
  doi     = {10.1051/proc:072108}
}

@article{Yan2005,
  author  = {Yan, Yubin},
  title   = {Smoothing properties in multistep backward difference method
             and time derivative approximation for linear parabolic equations},
  journal = {Int. J. Math. Math. Sci.},
  year    = {2005},
  volume  = {2005},
  number  = {4},
  pages   = {523--536},
  doi     = {10.1155/IJMMS.2005.523}
}

@article{Beale2009,
  author  = {Beale, J. Thomas},
  title   = {Smoothing properties of implicit finite difference methods
             for a diffusion equation in maximum norm},
  journal = {SIAM J. Numer. Anal.},
  year    = {2009},
  volume  = {47},
  number  = {4},
  pages   = {2476--2495},
  doi     = {10.1137/080731645}
}

@article{FKLL2018,
  author  = {Furihata, Daisuke and Kov{\'a}cs, Mih{\'a}ly and Larsson, Stig and Lindgren, Fredrik},
  title   = {Strong convergence of a fully discrete finite element approximation
             of the stochastic {Cahn--Hilliard} equation},
  journal = {SIAM J. Numer. Anal.},
  year    = {2018},
  volume  = {56},
  number  = {2},
  pages   = {708--731},
  doi     = {10.1137/17M1121627}
}

@article{soenjaya2026error,
  title={Error analysis of a fully discrete structure-preserving finite element scheme for a diffuse-interface model of tumour growth},
  author={Soenjaya, Agus L and Lin, Ping and Tran, Thanh},
  journal={IMA Journal of Numerical Analysis},
  pages={drag099},
  year={2026},
  publisher={Oxford University Press (OUP)}
}

@article{zhang2022generalized,
  title={{A generalized SAV approach with relaxation for dissipative systems}},
  author={Zhang, Yanrong and Shen, Jie},
  journal={Journal of Computational Physics},
  volume={464},
  pages={111311},
  year={2022},
  publisher={Elsevier}
}
\end{document}